\documentclass[10pt]{article}
\usepackage{amssymb,amsmath,amsthm,epsfig}
\usepackage{txfonts}
\usepackage{latexsym, enumerate,cite}
\usepackage{eepic}
\usepackage{booktabs}
\usepackage{afterpage}
\usepackage{epic}
\usepackage{graphicx}
\usepackage{color}
\usepackage{ifpdf}
\usepackage{subfigure}
\usepackage{tikz}
\usepackage{dsfont}
\usepackage{multirow}
\usepackage{makecell}
\usepackage{algorithm}
\usepackage{bm}
\usepackage{threeparttable}

\usepackage{multirow}
\usepackage{color}
\usepackage[colorlinks, linkcolor=blue,anchorcolor=blue,citecolor=blue,urlcolor=blue]{hyperref}
\usepackage[title]{appendix}
\usepackage{comment}
\graphicspath{{figs/}}

\numberwithin{equation}{section}

\theoremstyle{plain}
\newtheorem{lem}{Lemma}[section]
\newtheorem{thm}[lem]{Theorem}
\newtheorem{cor}{Corollary}[section]
\newtheorem{prop}{Proposition}[section]

\theoremstyle{definition}

\newtheorem{rem}{Remark}[section]

\DeclareMathOperator{\diag}{diag}
\allowdisplaybreaks

\newcommand{\ds}{\displaystyle}

\newcommand{\RR}{\mathbb{R}}

\newcommand{\nm}{\noalign{\smallskip}}

\renewcommand{\(}{\left(}
\renewcommand{\)}{\right)}

\newcommand{\sg}{{\bm{\sigma}}}
\newcommand{\ee}{\bm{e}}

\def \e{\ensuremath{\mathrm{e}}}
\def \i{\ensuremath{\mathrm{i}}}
\begin{document}

\title{Global uniqueness and nonuniqueness of square-modal radial Calder\'on problem in the plane\thanks{The work of B. Jin is supported by Hong Kong RGC General Research Fund (Project 14306824), Hong Kong RGC  ANR / RGC Joint
Research Scheme (A-CUHK402/24), and the work of L. Kong is supported by the postdoctoral fellowship scheme of The Chinese University of Hong Kong.}}
\author{
	{Bangti Jin} \thanks{Department of Mathematics, The Chinese University of Hong Kong, Shatin, N. T., Hong Kong SAR, P.R. China. Email: b.jin@cuhk.edu.hk}
	\and{Lingzheng Kong} \thanks{Department of Mathematics, The Chinese University of Hong Kong, Shatin, N. T., Hong Kong SAR, P.R. China. Email: lingzhengkong@cuhk.edu.hk; math\_klz@163.com}
}

\date{}%
\maketitle
% ----------------------------------------------------------------
\begin{abstract}
In this work, we investigate the uniqueness issue for the square-modal radial Calder\'on problem in the plane of recovering $N$ unknown layer conductivities from exactly $N$ distinct Fourier modal measurements, with prescribed concentric interfaces. First we establish an equivalence between the interior radial Calder\'on problem and the whole-space conductivity probing problem through their Fourier modal data, and for an arbitrary number of layers, derive a two-point secant-matrix criterion that provides a sufficient condition for uniqueness. Then for $N\leq 3$, we prove that, the layer conductivities are globally uniquely determined by any $N$ distinct Fourier modes, whereas for every $N\geq 4$ and any prescribed set of $N$ distinct Fourier orders, we construct strictly nested interface radii for which the measurement map lacks the injectivity. These results identify $N=4$ as the threshold at which global uniqueness can fail in the square-modal radial Calder\'on problem.
%35R30 Inverse problems for PDEs
%	35J05  	Laplace operator, Helmholtz equation (reduced wave equation), Poisson equation
%    35J25 	Boundary value problems for second-order elliptic equations
\end{abstract}

% ----------------------------------------------------------------
\section{Introduction}
The inverse conductivity problem, named after Alberto Calder\'on \cite{Calderon1980}, asks whether an unknown isotropic conductivity can be uniquely determined from the full Dirichlet-to-Neumann (DtN) map, which relates prescribed boundary voltages to the corresponding normal current fluxes. Equivalently, one may consider the Neumann-to-Dirichlet (NtD) map, which relates mean-free boundary currents to the corresponding boundary potentials with zero mean. For related developments on anisotropic conductivities, quasilinear models, and more general geometric settings, we refer interested readers to \cite{AstalaLassasPaivarinta2005,SUam1987,CFKKU_AM2021,FKOU_JFA2021,ADKL14,KKU_MA2023}.

In this work, we investigate a finite-measurement version of the radial Calder\'on problem for a conductivity that is piecewise constant on concentric disks in $\mathbb R^2$. More precisely, fix $N\in\mathbb{N}$ and let $A_1,\ldots,A_N$ denote the concentric layers defined by
\begin{equation}\label{concendisk}
A_k:=\{r_{k+1}<|x|< r_{k}\}, \;  k=1,2,\ldots, N-1, \quad A_N:=\{|x|< r_N\},
\end{equation}
with interfaces $ \Gamma_k:=\left\{|x|=r_k\right\},$ $k=1,2,\ldots,N$. The prescribed radii satisfy $r_1 >\cdots> r_N > 0$. Let $A = \cup_{k=1}^N A_k$, and let $\sigma_k>0$ denote the conductivity in $A_k$. The unknown conductivity parameter vector $\sg$ is given by
\begin{equation}\label{eq:sigma}
\bm\sigma=(\sigma_1,\ldots,\sigma_N)\in\mathcal P_N:=\{\bm\sigma\in (0,+\infty)^N: \sigma_k\ne\sigma_{k-1}\ \text{for }2\leq k\leq N\}.
\end{equation}
Radially layered media and multilayered composite structures arise in a wide range of practical applications, including biomedical imaging  \cite{DLU_jde2019,DGLL_IP2024}, geomagnetic monitoring \cite{DLLarma2019,DLLarma2020},  radial laminate waveguiding \cite{DKZ_JLMS2026,KZDFJCP2024}, and invisibility cloaking \cite{AKLL_CMP2013,GemidaLim_MathAnn2026}. Due to radial symmetry, this setting is analytically tractable and allows us to investigate precisely the relationship between the number of measurements and the number of unknown parameters.

Let $\gamma_{\bm\sigma}$ denote the conductivity in $A$, with $\gamma_{\bm\sigma}(x)=\sigma_k$ for $x\in A_k$.
For each $p\in\mathbb{N}$, consider the interior conductivity problem with the $p$-th Fourier boundary current $g_p(\theta)=\e^{\i p\theta}$:
\begin{equation}\label{eq:Neumann}
\begin{cases}
\ds\nabla\cdot(\gamma_{\sg}\nabla v_p)=0&\text{in }A,\\
\nm
\ds\gamma_{\sg}\partial_\nu v_p=\e^{\i p\theta}&\text{on } \Gamma_1,\\
\nm 
\ds \int_{\Gamma_1}v_p\,ds=0.&
\end{cases}
\end{equation}
The NtD map is defined by $\mathcal N_\sg: g_p\to v_p|_{\Gamma_1}$. Due to radial symmetry, $\mathcal N_\sg $ is diagonal in the Fourier basis \cite{AlbertiPetitPoonWaldspurger2026}:
\begin{equation}\label{eq:ntd}
\mathcal N_\sg g_p=\lambda_p(\sg)g_p.
\end{equation}
The central question is whether the square-modal forward map, which consists of exactly $N$ modal measurements for the $N$ unknown layer conductivities $\sg$, is globally injective. More precisely, we formulate the following problem.

\vspace{6pt}
\noindent
\textbf{Square-modal radial Calder\'on problem.}
Fix the partition $A$ in \eqref{concendisk}, and the current modes $I=(p_1,\ldots,p_N)$ with $1\leq p_1<\cdots<p_N$. Given the NtD eigenvalues $\lambda_{p_1}(\sg),\ldots,\lambda_{p_N}(\sg)$, we define the square-modal forward map
\begin{equation}\label{eq:LambdaI}
\Lambda_I:\mathcal P_N\longrightarrow\RR^N,\quad
\Lambda_I(\sg)=\(\lambda_{p_1}(\sg),\lambda_{p_2}(\sg),\ldots,\lambda_{p_N}(\sg)\)^T.
\end{equation}
The inverse problem is whether $\Lambda_I(\sg)=\Lambda_I(\sg^\dagger)$ implies $\sg=\sg^\dagger$.
\vspace{6pt}

The two-dimensional isotropic Calder\'on problem has a well-established global uniqueness theory. Kohn and Vogelius \cite{KohnVogelius1985} proved uniqueness results for piecewise real-analytic conductivities under suitable analyticity assumptions on the domain and interfaces. Nachman \cite{Nachman1996} proved global uniqueness for sufficiently regular conductivities and developed a constructive reconstruction method. Brown and Uhlmann \cite{BrownUhlmann1997} showed uniqueness for conductivities of lower regularity. Astala and P\"aiv\"arinta \cite{AstalaPaivarinta2006} established global uniqueness for uniformly positive, bounded measurable isotropic conductivities in the plane.  
These fundamental results rely on a knowledge of the full boundary operator and do not directly address uniqueness from a prescribed finite collection of measurements. For partial boundary data, Imanuvilov, Uhlmann, and Yamamoto \cite{ImanuvilovUhlmannYamamoto2010} established global uniqueness from partial boundary data.

The recovery of conductivities from reduced boundary data has also attracted considerable attention. Uniqueness from a single measurement was obtained for several classes of conductivity inclusions \cite{FriedmanIsakov1989,IsakovPowell1990,KangSeo_IP1996,KangSeo_SIAP1999,BarceloFabesSeo1994}.
Finite-measurement approaches have been further developed by Alberti et al \cite{AlbertiSantacesaria_FMS2019,AlbertiSantacesaria_ARMA2022,Alberti_Nonlinearity2023}, establishing uniqueness and stability under suitable finite-dimensional a priori assumptions. Very recently, Alberti, Poletti, Sanna, and Santacesaria \cite{Alberti_Arxiv2026} established almost-sure uniqueness from $2d+1$ random scalar measurements for $d$-dimensional analytic model classes, with an application to the Calder\'on problem.
These results motivate the study of finite-modal identifiability for radially layered conductivities, i.e., whether the finite-modal forward map is globally injective. In this work, we focus on the \emph{square-modal} regime, in which exactly $N$ prescribed distinct positive Fourier orders are used to recover the $N$ unknown layer conductivities. This setting represents a dimensionally balanced measurement regime, with the number of scalar data matching the number of unknown parameters, and is particularly significant. Radial symmetry decouples the governing equation into independent Fourier modes. Nonetheless, each modal response depends nonlinearly on all layer conductivities. Establishing global uniqueness requires a delicate analysis of the nonlinear forward map.
In this work, we address the global uniqueness, and identify a sharp dichotomy between the cases of at most three layers and those of four or more layers. More precisely, we make the following three contributions.

First, we establish an explicit correspondence of the two formulations in Proposition \ref{prop:mobius}. Specifically, we prove a fractional-linear relation \eqref{eq:mobius} between the interior NtD eigenvalue $\lambda_p(\bm\sigma)$
and the corresponding normalized exterior modal response $q_p(\bm\sigma)$, which is invertible
for any positive conductivities. Hence equality of the corresponding interior NtD eigenvalues in the radial Calder\'{o}n problem is equivalent to equality of the selected exterior modal responses. Then we derive an exact two-point identity involving a mixed polarization secant matrix $T_I(\bm\sigma,\widetilde{\bm\sigma})$, whose invertibility for every pair of admissible conductivity vectors provides a sufficient condition for injectivity of the forward map. 
%This condition also implies that, for exact data, the associated least-squares functional has a unique critical point, namely the true conductivity.

Second, we prove two global uniqueness results. For \emph{two layers}, in Corollary \ref{2layer_global}, we prove that the mixed polarization secant matrix is invertible for every strictly nested pair of radii and every choice of two distinct positive Fourier orders. Consequently, the square-modal forward map is globally injective. %This extends the particular modal choice $(p_1,p_2) = (1,2)$ in \cite[Remark~5.4]{KongDengZhu_IP2024} and yields global injectivity. 
For \emph{three layers}, in Theorem \ref{thm:T3-global-uniqueness}, we establish uniqueness for arbitrary strictly nested radii and every prescribed triple of distinct positive Fourier orders. The analysis relies on a completely different mechanism: after reducing the mixed determinant to a three-point evaluation determinant, we establish its strict sign through the positivity of an associated Wronskian. Then we employ a Bernstein polynomial expansion, together with symmetries among its coefficients, to reduce the required positivity verification to twelve representative expressions. This provides a global nondegeneracy result without imposing any additional restrictions on the selected Fourier orders or the layer geometry.

Third and last, for \emph{four or more layers}, the conclusion is fundamentally different. In Theorem \ref{thm:noninj-allN}, we prove that, for every $N\ge4$ and every prescribed set of $N$ distinct positive Fourier orders, there exists a strictly nested geometry for which the corresponding square-modal forward map is not injective. The construction begins with four layers, where a small-spacing asymptotic expansion exhibits two points in the same connected parameter regime at which the Jacobian determinant can have opposite signs, cf. Lemma \ref{lem:noninj-four-layer-x}. Then we employ a Schur-complement formula to show that the sign-changing property persists when further innermost layers are added. Finally, invariance of domain and the constancy of local orientation yield noninjectivity. It is worth emphasizing that the geometry is selected as part of the construction: the result does not assert failure of uniqueness for every fixed set of radii, nor does it rule out recovery from a larger number of Fourier modes. 
%In the constructed configurations, however, some exact square-modal data admit more than one conductivity vector, so the corresponding least-squares objective cannot have a unique global minimizer for those data.

Recently, there are two pieces \cite{KongDengZhu_IP2024,AlbertiPetitPoonWaldspurger2026} of work that are closely related to the radial Calder\'{o}n problem. Using generalized polarization tensors for multilayered conductivities, Kong et al \cite{KongDengZhu_IP2024} studied the whole-space conductivity probing problem, and established a conditional uniqueness criterion based on an algebraic identity and the invertibility of a mixed matrix associated with two conductivity configurations. Moreover, for two layers, they verified the nondegeneracy for the Fourier orders $(p_1,p_2) = (1,2)$ \cite[Remark~5.4]{KongDengZhu_IP2024}. Alberti, Petit, Poon and Waldspurger \cite{AlbertiPetitPoonWaldspurger2026} investigated the nonconvex least-squares formulation of the radial Calder\'on problem, proved the absence of spurious critical points in a noiseless setting with two scalar unknowns and obtained conditional results in higher-dimensional parameter spaces. The present work advances these two lines of research in two aspects. First, we establish global uniqueness for two- and three-layer conductivities with arbitrary prescribed distinct positive Fourier orders (which implies uniqueness of the critical points to the associated least-squares functional with exact data), which extends the two-layer result of \cite{KongDengZhu_IP2024,AlbertiPetitPoonWaldspurger2026} to three layers.
The three-layer analysis relies on a Wronskian--Bernstein positivity argument, which is fundamentally different from direct determinant factorization. Second, for every $N\geq4$, we construct strictly nested geometries for which the square-modal forward map fails to be injective, using a Jacobian sign-change argument and topological methods.

The rest of the paper is organized as follows. In Section~\ref{sec:equivalence-intro}, we  describe the equivalence of the interior radial Calder\'on problem to the whole-space probing problem. In Section~\ref{sec:conditional-intro}, we derive the mixed polarization secant matrix criterion and prove the two-layer uniqueness result. In Section~\ref{sec:three-intro}, we prove global injectivity of the square-modal forward map for three layers. In Section~\ref{sec:noninjectivity-allN-x}, we develop the four-layer sign-change construction and its extension to arbitrarily many layers. In Section~\ref{sec:numerical}, we present numerical experiments to complement the main theoretical findings.

\section{Equivalence to the whole-space probing problem}\label{sec:equivalence-intro}

In this section, we establish the equivalence of the interior radial Calder\'on problem \cite{AlbertiPetitPoonWaldspurger2026} to  the whole-space conductivity probing problem \cite{KongDengZhu_IP2024} in multi-layered concentric disks given by \eqref{concendisk}--\eqref{eq:sigma}. First, we derive the transfer recurrence for the interior NtD eigenvalues in \eqref{eq:ntd}.
In the subdomain $A_k$, a solution $v_p(r,\theta)$ of Fourier order $p$ takes the form
\[
v_p(r,\theta) = \(\alpha_{k,p}r^p+\beta_{k,p}r^{-p}\)
\e^{\i p\theta},
\quad \beta_{N,p}=0.
\]
The continuity of the potential and normal flux across $\Gamma_{k+1}$, for $k=1,\ldots,N-1$, gives
\begin{equation}\label{eq:transmission-coeff}
\begin{cases}
\ds \alpha_{k,p}r_{k+1}^{p}+\beta_{k,p}r_{k+1}^{-p}
=
\alpha_{k+1,p}r_{k+1}^{p}+\beta_{k+1,p}r_{k+1}^{-p},
\\
\nm
\ds \sigma_k
\(\alpha_{k,p}r_{k+1}^{p}-\beta_{k,p}r_{k+1}^{-p}\)
=
\sigma_{k+1}
\(\alpha_{k+1,p}r_{k+1}^{p}-\beta_{k+1,p}r_{k+1}^{-p}\).
\end{cases}
\end{equation}
Let $C_{k,p}=\beta_{k,p}/\alpha_{k,p}$ and define the interface contrasts
$
\vartheta_k
:=
\frac{\sigma_k-\sigma_{k+1}}
{\sigma_k+\sigma_{k+1}},$
$ k=1,\ldots,N-1.
$
Eliminating the coefficients in \eqref{eq:transmission-coeff} yields the following backward recurrence  \cite{AlbertiPetitPoonWaldspurger2026}:
\begin{equation}\label{eq:transfer}
\begin{aligned}
C_{N,p}=0,\quad
C_{k,p}=\frac{\vartheta_k r_{k+1}^{2p}+C_{k+1,p}}{1+\vartheta_k C_{k+1,p}r_{k+1}^{-2p}},\quad k=N-1,\ldots,1.
\end{aligned}
\end{equation}
On the outer boundary $\Gamma_1$, we have
\[
v_p|_{\Gamma_1}=\alpha_{1,p}r_1^p\left(1+C_{1,p}r_1^{-2p}\right)\e^{\i p\theta}
\quad \mbox{and}\quad 
\sigma_1\partial_{\nu} v_p|_{\Gamma_1} =
p\sigma_1\alpha_{1,p}r_1^{p-1}\left(1-C_{1,p}r_1^{-2p}\right)\e^{\i p\theta}.
\]
Consequently, the NtD eigenvalue $\lambda_p(\sg)$ in \eqref{eq:ntd} is given by
\begin{equation}\label{eq:muC}
\lambda_p(\sg)
=
\frac{r_1}{p\sigma_1}
\frac{r_1^{2p}+C_{1,p}}
{r_1^{2p}-C_{1,p}}.
\end{equation}

\subsection{The whole-space probing problem}
Let $A_0 = \RR^2\setminus \overline{A} = \{|x|> r_1\}$. In the whole-space formulation, the conductivity $\bm\sigma$ is extended to $A_0$ by the known, normalized value $\sigma_0=1$, with $\sigma_1\neq 1$:
\begin{equation}\label{eq:gamma}
\gamma_{\bm\sigma}(x)=
\begin{cases}
1,&x\in A_0,\\
\sigma_k,&x\in A_k,\quad k=1,\ldots,N.
\end{cases}
\end{equation}
Let $I=(p_1,\ldots,p_N)$ be an ordered $N$-tuple of distinct positive integers satisfying $1\leq p_1<\cdots<p_N$. Given a prescribed entire harmonic polynomial
\begin{equation}\label{eq:H}
H(r,\theta)=\sum_{p\in I}A_{p} r^{p} \e^{\i p\theta},
\quad A_{p}\ne0,
\end{equation}
consider the whole-space transmission problem
\begin{equation}\label{eq:scattering}
\begin{cases}
\ds\nabla\cdot(\gamma_{\sg}\nabla u)=0&\text{in }\RR^2,\\
\nm
\ds[u]=0,\quad [\gamma_{\sg}\partial_\nu u]=0
&\text{on }\Gamma_k,\;k=1,\ldots,N,\\
\nm
\ds u(x)-H(x)=O(|x|^{-1})&\text{as }|x|\to\infty.
\end{cases}
\end{equation}
The relations $[u]=0$ and $[\gamma_{\sg}\partial_\nu u]=0$ represent the continuity of the potential $u$ and the normal flux $\gamma_\sigma\partial_\nu u$ across each interface $\Gamma_k$, respectively. More explicitly, the relations read
\begin{equation}\label{eq:transmscds}
u|_{+}=u|_{-}\quad\mbox{and}\quad\sigma_{k-1}\partial_\nu u|_{+}=\sigma_{k}\partial_\nu u|_{-}\quad\mbox{on}\quad \Gamma_k,\quad k=1,2,\ldots,N,
\end{equation}
where $\nu$ denotes the unit outward normal to the disk enclosed by $\Gamma_k$, and the subscripts $|_{\pm}$ indicate traces taken from the exterior and interior of the disk, respectively.

Due to the radial symmetry of the geometry and conductivity, distinct Fourier modes decouple. For an order $p\geq1$, the exterior solution $u_p(r,\theta)$ has an explicit representation
\[
u_p(r,\theta)
:=A_p\(r^p+q_p(\sg)r^{-p}\)\e^{\i p\theta},\quad \text{in } A_0,
\]
where $q_p(\sg)\in\RR$ denotes the normalized exterior response, so that $A_pq_p(\sg)$ is the coefficient of the decaying perturbation. The inverse problem is to determine the unknown conductivity vector $\sg\in\mathcal P_N$ from the measured potential $u|_{\partial B_R}$, or equivalently the perturbation $(u-H)|_{\partial B_R}$. In the Fourier coordinates, the measurements of the transmission problem \eqref{eq:scattering}  are described by the finite-dimensional forward map $Q_I(\sg)=(q_{p_1}(\sg),\ldots,q_{p_N}(\sg))^T$.

\vspace{6pt}
\noindent
\textbf{Whole-space probing inverse problem.}
Fix the number $N$ of disks and their interfaces as in \eqref{concendisk}, the background conductivity $\sigma_0=1$, the illumination \eqref{eq:H}, and an observation circle $\partial B_R$ with $R>r_1$. We define the finite-dimensional forward map $Q_I$ by
\begin{equation}\label{eq:QI}
Q_I:\mathcal P_N\longrightarrow\RR^N,\quad
Q_I(\sg)=\(q_{p_1}(\sg),\ldots,q_{p_N}(\sg)\)^T.
\end{equation}
The inverse problem is whether $Q_I(\sg)=Q_I(\sg^\dagger)$ implies $\sg=\sg^\dagger$.
\vspace{6pt}

The layer-potential formulation in \cite{KongDengZhu_IP2024,KZDFJCP2024} uses the contrast parameters
\begin{equation}\label{eq:contrast}
\eta_k(\sg)=\frac{\sigma_k+\sigma_{k-1}}{2(\sigma_k-\sigma_{k-1})},
\quad \sigma_0=1,
\quad \beta_k(\sg):=2\eta_k(\sg)=\frac{\sigma_k+\sigma_{k-1}}{\sigma_k-\sigma_{k-1}}.
\end{equation}
For $p\geq1$, let
$D_p=\diag(r_1^{2p},r_2^{2p},\ldots,r_N^{2p})$  and $\bm v_p^T:=\ee^T D_p$,
where $\ee = \sum_{k=1}^N e_k$ and $e_k$ denotes the $k$-th standard  Cartesian basis vector of $\RR^N$. The order-$p$ generalized polarization matrix $M_p(\sg)$ is defined by
\begin{equation}\label{eq:Mp}
M_p(\sg)=\(m_{ij}^{(p)}(\sg)\)_{i,j=1}^N,
\quad
m_{ij}^{(p)}(\sg)=
\begin{cases}
(r_j/r_i)^{2p},&i<j,\\
-\beta_i(\sg),&i=j,\\
-1,&i>j.
\end{cases}
\end{equation}
For every $\sg\in\mathcal P_N$, the matrix $M_p(\sg)$ is invertible by the well-posedness of the positive-conductivity transmission problem \cite[Theorem 2.1]{KongDengZhu_IP2024}. The exact exterior response formula corresponding to \cite[Eq.~(5.19)]{KongDengZhu_IP2024} is given by
\begin{equation}\label{eq:qM}
q_p(\sg)=\bm v_p^T M_p(\sg)^{-1}\ee.
\end{equation}

\subsection{Equivalence of the modal measurements}\label{subsec22}

We now establish the exact correspondence between the Fourier modal measurements of the interior radial Calder\'on problem and the whole-space conductivity probing problem.

\begin{prop}\label{prop:mobius}
	For every $\sg\in\mathcal P_N$ and every integer $p\geq1$, there hold
	\begin{equation}\label{eq:mobius}
 		\lambda_p(\sg)=\frac{r_1[r_1^{2p}+q_p(\sg)]}{p[r_1^{2p}-q_p(\sg)]}>0\quad\mbox{and}
 		\quad
 		q_p(\sg)=\frac{r_1^{2p}[p\lambda_p(\sg)-r_1]}{p\lambda_p(\sg)+r_1}.
 	\end{equation}
 	In particular, $-r_1^{2p}<q_p(\sg)<r_1^{2p}$, and for any two conductivities $\sg,\widetilde\sg\in\mathcal P_N$,
 	\begin{equation}\label{eq:equiv}
 	q_p(\sg)=q_p(\widetilde\sg)
 	\quad\Longleftrightarrow\quad
 	\lambda_p(\sg)=\lambda_p(\widetilde\sg).
 	\end{equation}
 \end{prop}
\begin{proof}[\bf Proof]
By the continuity of the potential $u_p$ and the normal flux $\gamma_{\sg}\partial_\nu u_p $ across $\Gamma_1$, and using $\sigma_0=1$, we obtain
\[
u_p(r_1,\theta)=A_p(r_1^p+q_p(\sg)r_1^{-p})\e^{\i p\theta}\quad\mbox{and}\quad \gamma_{\sg}\partial_\nu u_p|_{-} =A_pp\(r_1^{p-1}-q_p(\sg)r_1^{-p-1}\)\e^{\i p\theta}.
\]
Hence the restriction of $u_p$ to $A$ solves the interior Neumann problem \eqref{eq:Neumann} with the boundary flux amplitude $A_p p(r_1^{p-1}-q_p(\sg)r_1^{-p-1})$. By linearity and uniqueness of the mean-zero solution of problem \eqref{eq:Neumann}, we have
	\[
	r_1^p+q_p(\sg)r_1^{-p}=\lambda_p(\sg) p(r_1^{p-1}-q_p(\sg)r_1^{-p-1}).
	\]
	Solving for $\lambda_p(\sg)$ and $q_p(\sg)$ gives the two identities in \eqref{eq:mobius}.
	The positivity of the NtD eigenvalue $\lambda_p$ follows from the Dirichlet energy identity
	\[
	\int_{A}\gamma_{\sg}|\nabla v_p|^2\,dx
	=\int_{\Gamma_1}\overline{v_p}\,\e^{\i p\theta}\,ds
	=2\pi r_1\lambda_p>0.
	\]
	Since $p\lambda_p(\sg)>0$ and $r_1>0$, we have
	\[
	-1<
	\frac{p\lambda_p(\sg)-r_1}
	{p\lambda_p(\sg)+r_1}
	<1.
	\]
	It follows that
$-r_1^{2p}<q_p(\sg)<r_1^{2p}$.
	Thus the fractional-linear transformations in \eqref{eq:mobius} are well-defined and mutually inverse, which proves the equivalence \eqref{eq:equiv}.
\end{proof}

Fix $N$ distinct positive Fourier indices $I=(p_1,\ldots,p_N)$. For two conductivity vectors $\sg,\widetilde\sg\in\mathcal P_N$, we define the mixed polarization secant matrix $T_I(\sg,\widetilde\sg)$ by
\begin{equation}\label{eq:defT}
\bigl[T_I(\sg,\widetilde\sg)\bigr]_{k\ell}
=\bigl[\bm v_{p_k}^T M^*_{p_k}(\sg)\bigr]_\ell\,
\bigl[ M^*_{p_k}(\widetilde\sg)\ee\bigr]_\ell,
\quad 1\le k,\ell\le N.
\end{equation}
Here $M^*$ denotes the classical adjugate, so that $M^{-1}=M^*/ \det M$. Note that the definition \eqref{eq:defT} coincides with the matrix $T_N$ in \cite[Eq.~(5.33)]{KongDengZhu_IP2024}. In particular, $T_I$ depends on both conductivity vectors and the selected Fourier orders $I$.

Next we show that $T_I$ yields exact two-point identities relating the differences of the modal measurements to those of the conductivity parameters. These identities provide the algebraic basis for the uniqueness analysis below.

\begin{prop}
	\label{lem:secant}
	For every $\sg,\widetilde\sg\in\mathcal P_N$, the following identity holds:
	\begin{equation}\label{eq:secantq}
	Q_I(\sg)-Q_I(\widetilde\sg)	=
	\mathcal E_I(\sg,\widetilde\sg)
	T_I(\sg,\widetilde\sg)
	[\bm\beta(\sg)-\bm\beta(\widetilde\sg)],
	\end{equation}
	where $\bm\beta(\sg)=(\beta_1(\sg),\ldots,\beta_N(\sg))^T$ is defined in \eqref{eq:contrast}, and $\mathcal E_I(\sg,\widetilde\sg)$ is a diagonal matrix
	\begin{equation}\label{eq:EI}
	\mathcal E_I(\sg,\widetilde\sg)
	:=
	\diag_{1\le k\le N}
	\left(\frac{1}{\det \(M_{p_k}(\sg)
		M_{p_k}(\widetilde\sg)\)}
	\right).
	\end{equation}
	Consequently,
	\begin{equation}\label{eq:secantmu}
	\Lambda_I(\sg)-\Lambda_I(\widetilde\sg)
	=
	\mathcal L_I(\sg,\widetilde\sg)
	T_I(\sg,\widetilde\sg)
	[\bm\beta(\sg)-\bm\beta(\widetilde\sg)],
	\end{equation}
	with the diagonal matrix
	\begin{equation}\label{eq:LI}
	\begin{aligned}
	\mathcal L_I(\sg,\widetilde\sg)
	=
	\diag_{1\le k\le N}
	\(
	\frac{2r_1^{2p_k+1}}
	{
		p_k
		[r_1^{2p_k}-q_{p_k}(\sg)]
		[r_1^{2p_k}-q_{p_k}(\widetilde\sg)]
		\det \(M_{p_k}(\sg)
		M_{p_k}(\widetilde\sg)\)
	}
	\).
	\end{aligned}
	\end{equation}
	In particular, every diagonal entry of $\mathcal E_I$ and $\mathcal L_I$ is nonzero.
\end{prop}

\begin{proof}[\bf Proof]
	For any invertible square matrices $A$ and $B$, the resolvent identity reads
	\begin{equation}\label{eq:resolvent}
	A^{-1}-B^{-1}=A^{-1}(B-A)B^{-1}.
	\end{equation}
	By \eqref{eq:Mp}, the off-diagonal entries of $M_p$ depend only on the prescribed geometry. Therefore, there holds
	\begin{equation}\label{eq:Mdiff}
	M_p(\widetilde\sg)-M_p(\sg)
	=\diag\(\bm\beta(\sg)-\bm\beta(\widetilde\sg)\),
	\end{equation}
	independently of $p$. Combining \eqref{eq:qM}, \eqref{eq:resolvent}, and \eqref{eq:Mdiff} gives
	\begin{align}
	q_p(\sg)-q_p(\widetilde\sg)
	&=\bm v_p^T M_p(\sg)^{-1}
	\diag(\bm\beta(\sg)-\bm\beta(\widetilde\sg))
	M_p(\widetilde\sg)^{-1}\ee\notag\\
	&=\sum_{\ell=1}^N
	\bigl[\bm v_p^T M_p(\sg)^{-1}\bigr]_\ell
	\bigl[M_p(\widetilde\sg)^{-1}\ee\bigr]_\ell
	[\beta_\ell(\sg)-\beta_\ell(\widetilde\sg)].\label{eq:component}
	\end{align}
	Using $M^{-1}=M^*/ \det M$ in \eqref{eq:component} for $p=p_k$, $k=1,\ldots,N$, yields \eqref{eq:secantq}. Next the relation \eqref{eq:mobius} gives
	\begin{equation}\label{eq:mobiusdifference}
	\begin{aligned}
	\lambda_p(\sg)-\lambda_p(\widetilde\sg)=
	\frac{2r_1^{2p+1}	[q_p(\sg)-q_p(\widetilde\sg)]}{p[r_1^{2p}-q_p(\sg)][r_1^{2p}-q_p(\widetilde\sg)]}.
	\end{aligned}
	\end{equation}
	Substituting the relation \eqref{eq:secantq} into \eqref{eq:mobiusdifference} proves the identity \eqref{eq:secantmu}. Finally, Proposition~\ref{prop:mobius} ensures that
	$-r_1^{2p}<q_p(\sg)<r_1^{2p}$
	for every $\sg\in\mathcal P_N$, and hence $r_1^{2p}-q_p(\sg)>0$. Moreover, $M_p(\sg)$ is invertible for $\sg\in\mathcal P_N$. It follows that every diagonal entry of $\mathcal E_I$ and $\mathcal L_I$ is nonzero.
\end{proof}

Now we comment on the preceding results. In \cite{KongDengZhu_IP2024}, the invertibility of the matrix $T_I$ is used to establish conditional uniqueness for an arbitrary number $N$ of layers via the two-point identity \eqref{eq:secantq}. For $N=2$, \cite[Remark~5.4]{KongDengZhu_IP2024} shows the invertibility for $(p_1,p_2)=(1,2)$, which yields global uniqueness. In \cite{AlbertiPetitPoonWaldspurger2026}, global injectivity of the radial Calder\'on forward map and uniqueness of the critical point of the associated least-squares objective are shown for two-layer conductivities. In general, the injectivity of the radial Calder\'on forward map is obtained under two assumptions, namely Jacobian invertibility and alternating signs.
Proposition~\ref{lem:secant} establishes an exact algebraic correspondence between the modal measurements in the two formulations. In particular, \eqref{eq:secantmu} provides an alternative criterion for injectivity in terms of the invertibility of $T_I$. We analyze the injectivity issue using the whole-space probing formulation.

\section{Conditional uniqueness via the mixed polarization secant matrix}\label{sec:conditional-intro}

In this section, using the equivalence of the modal measurements in Proposition~\ref{prop:mobius}, the invertibility of a mixed polarization matrix provides a criterion for the injectivity of the forward map $\Lambda_I$ of the interior radial Calder\'on problem.  
Further, we show that the two-point nondegeneracy condition implies nonsingularity of the Jacobian of $Q_I$.

\begin{thm}\label{Conditional_uniqueness}
	Let $I=(p_1,\ldots,p_N)$ be a fixed ordered $N$-tuple of distinct positive Fourier indices. Assume that
	\begin{equation}\label{eq:uniform-TN}
\det T_I(\sg,\widetilde\sg)\neq 0,
	\quad
	\forall\,\sg,\widetilde\sg\in\mathcal P_N.
	\end{equation}
	Then the forward map $Q_I$ is injective on $\mathcal P_N$. Moreover, the Jacobian of $Q_I$ is invertible. 
%	for every $\sg^\dagger\in\mathcal P_N$, the least-squares functional
%	\[
%	f_Q(\sg)
%	=\bigl\|Q_I(\sg)-Q_I(\sg^\dagger)\bigr\|_2^2
%	\]
%	has $\sg^\dagger$ as its unique critical point in $\mathcal P_N$.
\end{thm}

\begin{proof}[\bf Proof]
	The injectivity of $Q_I$ follows from the argument in \cite[Theorem~5.5]{KongDengZhu_IP2024}. For completeness, we sketch the key step. Suppose that $Q_I(\sg)=Q_I(\widetilde\sg)$ for some $\sg,\widetilde\sg\in\mathcal P_N$. By the two-point identity \eqref{eq:secantq}, the invertibility of $\mathcal E_I(\sg,\widetilde\sg)$, and assumption \eqref{eq:uniform-TN}, we obtain $\bm\beta(\sg)=\bm\beta(\widetilde\sg)$. 
	Using \eqref{eq:contrast}, the conductivities can be recovered recursively from
	\begin{equation}\label{eq:noninj-x-coordinates}
	\sigma_0=1,\quad
	\sigma_j=\sigma_{j-1}\frac{\beta_j+1}{\beta_j-1},
	\quad j=1,\ldots,N.
	\end{equation}
Thus it follows that $\sg=\widetilde\sg$, and $Q_I$ is injective. Next we show that the Jacobian of $Q_I$ is nonsingular throughout $\mathcal P_N$. 
	The contrast variables enter $M_p$ \eqref{eq:Mp} only through its diagonal entries $-\beta_j(\sg)$, and therefore
	\[
	\frac{\partial M_p}{\partial \beta_j}=-e_je_j^T.
	\]
	The inverse matrix differentiation formula gives
	\[
	\frac{\partial M_p^{-1}}{\partial \beta_j}
	=-M_p^{-1}\frac{\partial M_p}{\partial \beta_j}M_p^{-1}
	=M_p^{-1}e_je_j^TM_p^{-1}.
	\]
Then it follows from \eqref{eq:qM} that
	\begin{equation}\label{pMpj}
\begin{aligned}
\frac{\partial q_p}{\partial \beta_j}
=\bm v_p^TM_p^{-1}e_j\,e_j^TM_p^{-1}\ee=\frac{\bigl[\bm v_p^TM_p^*\bigr]_j
	\bigl[M_p^*\ee\bigr]_j}{\(\det M_p\)^2}.
\end{aligned}
	\end{equation}
	By the definitions of $T_I$ and $\mathcal E_I$, expressing $\widehat Q_I(\bm\beta):=Q_I(\sg(\bm\beta))$ for the modal response in the contrast coordinate yields
	\[
	D_{\bm\beta}\widehat Q_I(\bm\beta(\sg))
	=\mathcal E_I(\sg,\sg)T_I(\sg,\sg).
	\]
By the chain rule (on the map $\sg\mapsto\bm\beta(\sg)$), we obtain the Jacobian factorization
	\begin{equation}\label{eq:Jacobian-Q-critical}
	DQ_I(\sg)
	=\mathcal E_I(\sg,\sg)
	T_I(\sg,\sg)
	D\bm\beta(\sg).
	\end{equation}
	Moreover, differentiating \eqref{eq:contrast} and using the lower triangular structure of $D\bm\beta(\sg)$ give
	\[
		\det D\bm\beta(\sg)
	=\prod_{k=1}^N
	\frac{-2\sigma_{k-1}}{(\sigma_k-\sigma_{k-1})^2}
	\neq0,
	\quad \sg\in\mathcal P_N.
	\]
	Thus $\mathcal E_I(\sg,\sg)$ and $D\bm\beta(\sg)$ are invertible. Together with \eqref{eq:uniform-TN}, the factorization \eqref{eq:Jacobian-Q-critical} implies
	$	\det DQ_I(\sg)\neq0,$ for
	any $\sg\in\mathcal P_N.$ This completes the proof of the theorem.
\end{proof}

\cite[Remark~5.4]{KongDengZhu_IP2024} shows that the invertibility condition holds for $(p_1,p_2)=(1,2)$. Next we extend this result to any two distinct positive Fourier orders and, by Theorem~\ref{Conditional_uniqueness}, establish global uniqueness for two-layer conductivities.

\begin{cor}\label{2layer_global}
	For any fixed radii $r_1>r_2>0$ and any positive integers $1\leq p_1<p_2$, the forward map
	\[
	Q_I:\mathcal P_2\longrightarrow\mathbb R^2,
	\quad I=(p_1,p_2),
	\]
	is injective. Moreover, the Jacobian of $Q_I$ is invertible. 
	%Moreover, for every $\sg^\dagger\in\mathcal P_2$, the least-squares functional $f_Q(\bm\sigma)$	has $\sg^\dagger$ as its unique critical point in $\mathcal P_2$.
\end{cor}

\begin{proof}[\bf Proof]
	By Theorem~\ref{Conditional_uniqueness}, it suffices to verify \eqref{eq:uniform-TN} for $N=2$ and arbitrary $1\leq p_1<p_2$. Let $
	t_k:=(\frac{r_2}{r_1})^{2p_k}$ for $k=1,2$.
	Since $0<\frac{r_2}{r_1}<1$ and $p_1<p_2$, we have $0<t_2<t_1<1$. By the definition \eqref{eq:defT}, we have 
	\[
	T_I(\sg,\widetilde\sg)
	=\begin{pmatrix}
	r_1^{2p_1}\(\beta_2(\sg)-t_1\)
	\(\beta_2(\widetilde\sg)+t_1\)
	& r_1^{2p_1}t_1\(\beta_1(\sg)+1\)
	\(\beta_1(\widetilde\sg)-1\)\\[2mm]
	r_1^{2p_2}\(\beta_2(\sg)-t_2\)
	\(\beta_2(\widetilde\sg)+t_2\)
	& r_1^{2p_2}t_2\(\beta_1(\sg)+1\)
	\(\beta_1(\widetilde\sg)-1\)
	\end{pmatrix}.
	\]
	Consequently,
	\begin{equation}\label{2layer_factor}
	\begin{aligned}
	\det T_I(\sg,\widetilde\sg)
	=r_1^{2(p_1+p_2)}(t_2-t_1)
	\(\beta_1(\sg)+1\)
	\(\beta_1(\widetilde\sg)-1\)
	\bigl[\beta_2(\sg)\beta_2(\widetilde\sg)+t_1t_2\bigr].
	\end{aligned}
	\end{equation}
	For every $\sg,\widetilde\sg\in\mathcal P_2$, positivity of the conductivities and the nonvanishing interface contrasts imply
	\[
	\beta_j(\sg),\,\beta_j(\widetilde\sg)
	\in(-\infty,-1)\cup(1,\infty),
	\quad j=1,2.
	\]
	In particular, $ |\beta_2(\sg)\beta_2(\widetilde\sg)|>1>t_1t_2$.
	Thus every factor in \eqref{2layer_factor} is nonzero. Hence \eqref{eq:uniform-TN} holds for every pair $\sg,\widetilde\sg\in\mathcal P_2$, and the conclusion follows from Theorem~\ref{Conditional_uniqueness}.
\end{proof}

\begin{rem}
Corollary~\ref{2layer_global} naturally raises the question of whether global uniqueness extends to conductivities with more than two layers for arbitrary distinct positive Fourier orders. However, even for $N=3$, the determinant of the matrix $T_I$ involves considerably more complicated algebraic expressions and does not yield a direct nonvanishing criterion from the partial factorization as in \eqref{2layer_factor}. Thus, the argument does not directly extend to the three-layer case.
\end{rem}

\section{Global uniqueness for the three-layer radial Calder\'on problem}\label{sec:three-intro}

In this section, we establish global uniqueness for the three-layer radial Calder\'on problem using any three distinct positive Fourier modes. The main difficulty lies in establishing the nondegeneracy of the mixed polarization secant matrix $T_I$, whose determinant involves a more complicated algebraic structure than in the two-layer case. We reduce the determinant to a three-point evaluation determinant and establish its strict sign through a Wronskian positivity argument based on Bernstein polynomial expansions. Together with Theorem~\ref{Conditional_uniqueness}, this yields both the global injectivity of the forward map $Q_I$ and the uniqueness of the critical point of the associated least-squares functional.

\subsection{The determinant of the mixed polarization secant matrix}
\label{sec:six}

We specialize to the three-layer case $N=3$ and fix $I=(p_1,p_2,p_3)$ with $1\le p_1<p_2<p_3$. We define the geometric parameters
\[
s=\left(\frac{r_2}{r_1}\right)^2,\quad
t=\left(\frac{r_3}{r_2}\right)^2,\quad 0<s,t<1.
\]
For two conductivity vectors $\sg,\widetilde\sg\in\mathcal P_3$, we denote the contrast parameters associated with $\widetilde\sg$ by
\[
\widetilde\beta_j
:=\beta_j(\widetilde\sg)
=\frac{\widetilde\sigma_j+\widetilde\sigma_{j-1}}
{\widetilde\sigma_j-\widetilde\sigma_{j-1}},
\quad j=1,2,3,
\]
where $\widetilde\sigma_0=\sigma_0=1$. We use the reciprocal contrast parameters
$\xi=\beta_2^{-1}$, $ \eta=\widetilde\beta_2^{-1}$, $\mu=\beta_3^{-1}$ and $ \vartheta=\widetilde\beta_3^{-1}$, and let $\bm\zeta=(\xi,\eta,\mu,\vartheta)$. Since the conductivities are positive and adjacent layer conductivities are distinct,
$\xi,\eta,\mu,\vartheta\in(-1,1)\setminus\{0\}$.
For $p>0$, set $X_p=s^p$ and $Y_p=t^p$. By the identity \eqref{eq:Mp}, we have
\[
M_p(\sg)=\begin{pmatrix}
-\beta_1&X_p&X_pY_p\\-1&-\beta_2&Y_p\\-1&-1&-\beta_3
\end{pmatrix},\quad
\bm v_p=r_1^{2p}(1,X_p,X_pY_p)^T.
\]
The matrix $M_p(\widetilde\sg)$ is obtained from $M_p(\sg)$ by replacing each $\beta_j$ with $\widetilde\beta_j$, $j=1,2,3$.
For any $p>0$, we define
\begin{equation}\label{eq:ABC}
\mathsf A_p=1-\xi s^p+\xi\mu t^p-\mu(st)^p,\quad 
\mathsf B_p=1+\eta s^p+\eta\vartheta   t^p+\vartheta  (st)^p,\quad
\mathsf C_p=(1-\mu t^p)(1+\vartheta   t^p).
\end{equation}

\begin{lem}	\label{lem:det-reduction}
Let
\begin{equation}\label{eq:Ddef}
	\mathcal D_I(\xi,\eta,\mu,\vartheta;s,t)
	=\det\begin{pmatrix}
	\mathsf A_{p_1}\mathsf B_{p_1}&s^{p_1}\mathsf C_{p_1}&(st)^{p_1}\\
	\mathsf A_{p_2}\mathsf B_{p_2}&s^{p_2}\mathsf C_{p_2}&(st)^{p_2}\\
	\mathsf A_{p_3}\mathsf B_{p_3}&s^{p_3}\mathsf C_{p_3}&(st)^{p_3}
	\end{pmatrix}.
	\end{equation}
	Then
	\begin{equation}\label{eq:T-D}
	\det T_I=\Theta_I\,\mathcal D_I,
	\quad
	\Theta_I=
	\Big(\prod_{k=1}^3r_1^{2p_k}\Big) (1+\beta_1)^2(1-\widetilde\beta_1)^2
	\frac{(1+\xi)(1-\eta)}
	{(\xi\eta\mu\vartheta  )^2}>0.
	\end{equation}
	Moreover, $\mathcal D_I$ has an explicit three-term expansion
	\begin{equation}\label{eq:Dthree}
	\begin{aligned}
	\mathcal D_I={}&
	\sum_{(i,j,k)\in\{(1,2,3),(2,3,1),(3,1,2)\}}
	\mathsf A_{p_i}\mathsf B_{p_i}\,s^{p_j+p_k}
	(t^{p_k}-t^{p_j})(1+\mu\vartheta   t^{p_j+p_k}).
	\end{aligned}
	\end{equation}
	In particular, $\mathcal D_I$ is divisible by $s^{p_1+p_2}t^{p_1}(1-s)(1-t)$, and
	\begin{equation}\label{eq:Qdef}
	\mathcal Q_I=
	-\frac{\mathcal D_I}
	{s^{p_1+p_2}t^{p_1}(1-s)(1-t)}
	\in\mathbb R[\xi,\eta,\mu,\vartheta  ,s,t].
	\end{equation}
	Thus $\det T_I=-\Theta_Is^{p_1+p_2}t^{p_1}(1-s)(1-t)\mathcal Q_I$.
\end{lem}

\begin{proof}[\bf Proof]
By computing the adjugates explicitly, with the notation $X=s^p$ and $Y=t^p$, we have
	\[
	\begin{aligned}
	\bm v_p^T M^*_p(\sg )
	&=r_1^{2p}\big(\beta_2\beta_3-\beta_2XY-\beta_3X+Y,\,
	X(\beta_1+1)(\beta_3-Y),\,XY(\beta_1+1)(\beta_2+1)\big),\\
	M^*_p(\widetilde\sg )\ee
	&=\big(\widetilde\beta_2\widetilde\beta_3+\widetilde\beta_2XY+\widetilde\beta_3X+Y,\,
	(\widetilde\beta_1-1)(\widetilde\beta_3+Y),\,(\widetilde\beta_1-1)(\widetilde\beta_2-1)\big)^T.
	\end{aligned}
	\]
	Using the identities 
    \begin{align*}
        \beta_2\beta_3-\beta_2XY-\beta_3X+Y&=\mathsf A_p/(\xi\mu),\\
        \widetilde\beta_2\widetilde\beta_3+\widetilde\beta_2XY+\widetilde\beta_3X+Y&=\mathsf B_p/(\eta\vartheta  ),\\
	(\beta_3-Y)(\widetilde\beta_3+Y)&=\mathsf C_p/(\mu\vartheta  ),
    \end{align*}
	the row corresponding to $p$ in $T_I$ is given by
	\[
	r_1^{2p}\left(\frac{\mathsf A_p\mathsf B_p}{\xi\eta\mu\vartheta  },
	\frac{(\beta_1+1)(\widetilde\beta_1-1)}{\mu\vartheta  }s^p\mathsf C_p,
	(\beta_1+1)(\beta_2+1)(\widetilde\beta_1-1)(\widetilde\beta_2-1)(st)^p\right).
	\]
	Then extracting the corresponding factors from the rows and columns gives \eqref{eq:T-D}. Expanding    \eqref{eq:Ddef} along the first column gives
	\[
	\mathcal D_I=\sum_{(i,j,k)\in\{(1,2,3),(2,3,1),(3,1,2)\}}
	\mathsf A_{p_i}\mathsf B_{p_i}s^{p_j+p_k}
	\big(\mathsf C_{p_j}t^{p_k}-\mathsf C_{p_k}t^{p_j}\big).
	\]
	The identity
	$\mathsf C_{p_j}t^{p_k}-\mathsf C_{p_k}t^{p_j}
	=(t^{p_k}-t^{p_j})(1+\mu\vartheta   t^{p_j+p_k})$
	implies the formula \eqref{eq:Dthree}. Every summand of \eqref{eq:Dthree} contains
	$s^{p_1+p_2}t^{p_1}$. At $s=1$,
	$\mathsf A_p\mathsf B_p=(1-\xi)(1+\eta)\mathsf C_p$, so the first and second
	columns in \eqref{eq:Ddef} are proportional.
	At $t=1$, the second column is
	$(1-\mu)(1+\vartheta  )$ times the third column.
	Hence $(1-s)(1-t)$ is also a factor. This proves the polynomial divisibility and alos the relation \eqref{eq:Qdef}.
\end{proof}

The polynomial $\mathcal Q_I$ also admits an explicit representation without a determinant.
For $d\in\mathbb N$, we define 
\[
S_d(t):=\frac{1-t^d}{1-t} = \sum_{k=1}^d  t^{k-1}.
\]
With  $d_{ij}:=p_j-p_i>0$, the formula \eqref{eq:Dthree} gives
\begin{equation}\label{eq:Qexplicit}
\begin{aligned}
\mathcal Q_I=\frac{1}{1-s}\Big[&
s^{d_{13}}t^{d_{12}}S_{d_{23}}(t)
(1+\mu\vartheta   t^{p_2+p_3})\mathsf A_{p_1}\mathsf B_{p_1}
-s^{d_{23}}S_{d_{13}}(t)
(1+\mu\vartheta   t^{p_1+p_3})\mathsf A_{p_2}\mathsf B_{p_2}+S_{d_{12}}(t)
(1+\mu\vartheta   t^{p_1+p_2})\mathsf A_{p_3}\mathsf B_{p_3}\Big].
\end{aligned}
\end{equation}
The numerator vanishes at $s=1$; hence \eqref{eq:Qexplicit} represents a polynomial.

\begin{prop}\label{prop:degree}
	For any $1\le p_1<p_2<p_3$, the six-variable polynomial $\mathcal Q_I$ has \emph{exact} multidegree
	\[
	\deg_{(\xi,\eta,\mu,\vartheta  ,s,t)}\mathcal Q_I
	=(1,1,2,2,2p_3-1,2(p_2+p_3)-1).
	\]
\end{prop}
\begin{proof}[\bf Proof]
	The first column in \eqref{eq:Ddef} has contrast multidegree at most $(1,1,1,1)$, while the second column is of degree at most $(0,0,1,1)$. Thus the determinant is of degree at most $(1,1,2,2)$ in $(\xi,\eta,\mu,\vartheta  )$.
	In each term of the determinant, the respective $s$-degrees contributed by the three columns are at most $2p_i,p_j,p_k$, where $i,j,k$ are distinct. Hence $\deg_s\mathcal D_I\le 2p_3+p_1+p_2$.
	Similarly, $\deg_t\mathcal D_I\le p_1+2p_2+2p_3$.
	Then dividing by the exact factors in \eqref{eq:Qdef} gives
	\[
	\deg_s\mathcal Q_I\le 2p_3-1,
	\quad\deg_t\mathcal Q_I\le 2(p_2+p_3)-1.
	\]
	Both bounds are sharp. Indeed, the coefficient of $s^{2p_3+p_1+p_2}$ in $\mathcal D_I$ is
	\[
	-(\xi+\mu t^{p_3})(\eta+\vartheta   t^{p_3})
	(t^{p_2}-t^{p_1})(1+\mu\vartheta   t^{p_1+p_2}),
	\]
	which is not the zero polynomial. This coefficient also contains nonzero terms of degree one in $\xi$ and $\eta$ and of degree two in $\mu$ and $\vartheta$, respectively. Hence the contrast-degree bounds are attained. Similarly, the maximal possible $t$-degree is $p_1+2p_2+2p_3$. Its coefficient is
	\[
	\mu^2\vartheta  ^2s^{p_1}(s^{p_2}-s^{p_3})(\xi\eta+s^{p_2+p_3}),
	\]
	which is also not the zero polynomial. Consequently,
	\[
	\deg_s\mathcal D_I=2p_3+p_1+p_2\quad\mbox{and}
	\quad
	\deg_t\mathcal D_I=p_1+2p_2+2p_3.
	\]
	Since
	$\mathcal D_I=-s^{p_1+p_2}t^{p_1}(1-s)(1-t)\mathcal Q_I$,
	we conclude 
	\[	
	\deg_s\mathcal Q_I=2p_3-1\quad\mbox{and}
	\quad
	\deg_t\mathcal Q_I=2(p_2+p_3)-1.
	\]
	The asserted multidegree follows.
\end{proof}

To analyze the nonvanishing of the  matrix, we use a positivity criterion based on multivariate Bernstein expansions.

\begin{lem}\label{lem:bernstein-positivity}
	Let $P=\sum_{\bm 0\le\bm j\le\bm m}	a_{\bm j}\bm z^{\bm j}\in\mathbb R[z_1,\ldots,z_d]$ be a multivariate polynomial with $\deg_{z_j}P\le m_j$, $ j=1,\ldots,d,$ where $\bm m=(m_1,\ldots,m_d)\in(\mathbb N\cup 0)^d$. Then $P$ admits a unique tensor-product	Bernstein expansion
	\begin{equation}\label{eq:bernstein-expansion}
	P(\bm z)=\sum_{\bm 0\le\bm k\le\bm m}b_{\bm k}B_{\bm k}^{\bm m}(\bm z),
	\end{equation}
	where the tensor-product Bernstein basis functions and the corresponding coefficients are given, respectively, by
	\begin{equation}\label{eq:bernstein-coefficients}
	B_{\bm k}^{\bm m}(\bm z)=\prod_{j=1}^d C_{m_j}^{k_j}z_j^{k_j}(1-z_j)^{m_j-k_j}\quad \mbox{and}\quad 
	b_{\bm k}=\sum_{\bm 0\le\bm j\le\bm k}a_{\bm j}\prod_{\ell=1}^d\frac{C_{k_\ell}^{j_\ell}}{C_{m_\ell}^{j_\ell}},
	\end{equation}
where $C^j_k$ denotes the binomial coefficient. Moreover, if $b_{\bm k}\ge0$ for all $\bm k$, $b_{\bm k_*}>0$ for at least one $\bm k_*,$ then
	$P(\bm z)>0$ for all $\bm z\in(0,1)^d$.
	In addition, $P\ge0$ on $[0,1]^d$.
\end{lem}

\begin{proof}[\bf Proof]
To derive the coefficient formula, we use the classical power-to-Bernstein identity \cite[Eq.~(15)]{Farouki2012}
	\[
	t^j=\sum_{k=j}^{m}\frac{C_{k}^{j}}{C_{m}^{j}}B_k^m(t),
	\quad 0\le j\le m.
	\]
Using this identity on each coordinate gives
\[
\bm  z^{\bm  j}	=\sum_{\bm  j\le\bm  k\le\bm  m} \left(
\prod_{\ell=1}^{d}\frac{C_{k_\ell}^{j_\ell}}{C_{m_\ell}^{j_\ell}} \right) B_{\bm  k}^{\bm  m}(\bm  z).
\]
Consequently, substituting into
	$
	P(\bm  z)=\sum_{\bm  0\le\bm  j\le\bm  m}a_{\bm  j}\bm  z^{\bm j}
	$
	and interchanging the finite sums yields
	\[
	P(\bm  z)=\sum_{\bm  0\le\bm  k\le\bm  m}\left[
	\sum_{\bm  0\le\bm  j\le\bm  k}a_{\bm  j}\prod_{\ell=1}^{d}\frac{C_{k_\ell}^{j_\ell}}{C_{m_\ell}^{j_\ell}}
	\right]
	B_{\bm  k}^{\bm  m}(\bm  z).
	\]
	This establishes the coefficient formula in \eqref{eq:bernstein-coefficients}. 	
	For every $\bm z\in[0,1]^d$, we have
	\[
	B_{\bm k}^{\bm m}(\bm z)\ge0\quad\mbox{and}
	\quad
	\sum_{\bm 0\le\bm k\le\bm m}B_{\bm k}^{\bm m}(\bm z)=1.
	\]
	Furthermore, $B_{\bm k}^{\bm m}(\bm z)>0$ for every $\bm z\in(0,1)^d.$ Consequently, if all Bernstein coefficients are nonnegative and at least one is strictly positive, then
	\[
	P(\bm z) \ge b_{\bm k_*}B_{\bm k_*}^{\bm m}(\bm z)>0,\quad \forall \bm z\in(0,1)^d.
	\]
	 The nonnegativity on the closed cube follows immediately.
\end{proof}

\begin{rem}
	Nonnegativity of all Bernstein coefficients is sufficient, but not necessary, for a polynomial to be nonnegative. Moreover, the strict positivity criterion in Lemma~\ref{lem:bernstein-positivity} applies to the interior of the parameter cube and does not require strict positivity on its boundary.
\end{rem}

Let
\[
\bm z=\left(\frac{1+\xi}{2},\frac{1+\eta}{2},
\frac{1+\mu}{2},\frac{1+\vartheta}{2},s,t\right),
\quad
\bm m_I=(1,1,2,2,2p_3-1,2(p_2+p_3)-1).
\]
By Lemma~\ref{lem:bernstein-positivity}, the polynomial $\mathcal Q_I$ in \eqref{eq:Qdef} admits a tensor-product Bernstein expansion of multidegree $\bm m_I$. The number of Bernstein coefficient positions is
\[
\prod_{j=1}^6\((\bm m_I)_j+1\)=144p_3(p_2+p_3)\geq 2160.
\]
In particular, the number of Bernstein coefficient positions increases with the prescribed Fourier orders, making a direct coefficient-by-coefficient positivity verification increasingly cumbersome.

To reduce the number of coefficient functions, we treat the geometric parameters $s,t$ as fixed and expand $\mathcal Q_I$ only in the four contrast variables. With $\bm m_c=(1,1,2,2)$ and $\bm\zeta:=(\xi,\eta,\mu,\vartheta )$, we obtain
\[
\mathcal Q_I(\bm\zeta;s,t)
=\sum_{\bm 0\leq\bm k\leq\bm m_c}
b_{\bm k}(s,t)
B_{\bm k}^{\bm m_c}
\left(\frac{\bm 1+\bm\zeta}{2}\right).
\]
%[{\color{red}what is $\mathfrak b_{\bm k}^I(s,t)$?}]
This expansion involves only $2\cdot2\cdot3\cdot3=36$ coefficient functions, independently of the Fourier orders.

The reductions decrease the number of coefficient functions from $144p_3(p_2+p_3)$ to 36. However, these functions still depend on the prescribed Fourier orders through polynomials of increasing degrees. Establishing their positivity directly would require further order-dependent analysis. To obtain a unified proof for arbitrary Fourier orders, we exploit the determinant structure to reduce the nonvanishing problem to a strict convexity criterion. The resulting Wronskian is a polynomial of multidegree at most $(1,1,2,2)$ in the contrast variables, independent of the Fourier orders. Its symmetries further reduce the positivity verification to twelve representative Bernstein coefficients, regardless of the Fourier orders.

\subsection{Uniform four-contrast Wronskian certificate}\label{sec:uniform}

The determinant in \eqref{eq:Ddef} admits an equivalent three-point evaluation representation. For $p>0$, set
\begin{equation}\label{eq:FG-def}
F(p)=\frac{\mathsf A_p\mathsf B_p}{s^pt^p},\quad
G(p)=\frac{\mathsf C_p}{t^p}.
\end{equation}
Then
\begin{equation}\label{eq:D-FG}
\mathcal D_I
	=\bigg(\prod_{k=1}^3s^{p_k}t^{p_k}\bigg)
	\det\begin{pmatrix}
	F(p_1)&G(p_1)&1\\
	F(p_2)&G(p_2)&1\\
	F(p_3)&G(p_3)&1
	\end{pmatrix}.
\end{equation}
Thus it suffices to establish that $G$ is strictly increasing and $F\circ G^{-1}$ is strictly convex. To this end, we view $p$ as a continuous positive variable and use the logarithmic geometric parameters $
\ell_s=-\log s>0$, $\ell_t=-\log t>0$,
$X=e^{-\ell_s p}$ and $Y=e^{-\ell_t p}$.
Throughout, primes denote differentiation with respect to $p$, with the contrast parameters $\bm\zeta$ and the geometric parameters $\ell_s,\ell_t$ held fixed.

\begin{lem}\label{lem:H-symmetry}
	For every $p>0$ and every $\bm\zeta:=(\xi,\eta,\mu,\vartheta )\in(-1,1)^4$, the Wronskian function $\mathcal W(p;\bm\zeta)$ defined by
	\begin{equation}\label{wron_func}
	\mathcal W(p;\bm\zeta) = \frac{XY^2}{\ell_t}\(F''(p;\bm\zeta)G'(p;\bm\zeta)-F'(p;\bm\zeta)G''(p;\bm\zeta)\)
	\end{equation}
	satisfies
	\[
	\mathcal W(p;\xi,\eta,\mu,\vartheta  )=\mathcal W(p;-\xi,-\eta,-\mu,-\vartheta  )=\mathcal W(p;\eta,\xi,\vartheta  ,\mu).
	\]
\end{lem}
\begin{proof}[\bf Proof]
	Let $\mathsf F$ and $\mathsf S$ denote the transformations
	\[
	\mathsf F(\xi,\eta,\mu,\vartheta  )
	=(-\xi,-\eta,-\mu,-\vartheta  )\quad\mbox{and}\quad
	\mathsf S(\xi,\eta,\mu,\vartheta  )
	=(\eta,\xi,\vartheta  ,\mu),
	\]
	and let $R_p=\mathsf A_p\mathsf B_p$. For either transformation, we denote the transformed quantities by $R_p^*$ and $\mathsf C_p^*$. It follows from \eqref{eq:ABC} that
	\[
	\mathsf C_p^*-\mathsf C_p=2(\mu-\vartheta  )Y
	\quad\mbox{and}\quad
	\begin{aligned}
	R_p^*-R_p=2(\xi-\eta)X\mathsf C_p+2(\mu-\vartheta  )(1+\xi)(1-\eta)XY.
	\end{aligned}
	\]
	Consequently,
	\[
	\begin{aligned}
	F^*=F+aG+b \quad\mbox{and}\quad	G^*=G+c,
	\end{aligned}
	\]
	with $
	a=2(\xi-\eta)$, $b=2(\mu-\vartheta  )(1+\xi)(1-\eta)$ and $
	c=2(\mu-\vartheta  )$ independent of $p$. Therefore,
	\[
	\begin{aligned}
	(F^*)''(G^*)'-(F^*)'(G^*)''=(F''+aG'')G' -(F'+aG')G''=F''G'-F'G''.
	\end{aligned}
	\]
	Since $XY^2/\ell_t$ is invariant under both transformations, we conclude 
	\[
	\mathcal W(p;\xi,\eta,\mu,\vartheta  )=\mathcal W(p;-\xi,-\eta,-\mu,-\vartheta  )=\mathcal W(p;\eta,\xi,\vartheta  ,\mu).
	\]
	This completes the proof of the lemma.
\end{proof}

\begin{lem}
	\label{lem:Wronskian}
	For any $p>0$ and $\bm\zeta=(\xi,\eta,\mu,\vartheta)  \in(-1,1)^4$, we have
$\mathcal W(p)>0$ for any $X,Y\in (0,1)$.
\end{lem}
\begin{proof}[\bf Proof]
	From \eqref{eq:ABC}, we deduce 
	\[
		\begin{aligned}
	R_p=R_p(\bm\zeta;X,Y):=\mathsf A_p\mathsf B_p& = 1+(\xi\mu+\eta\vartheta  )Y
	+\xi\eta\mu\vartheta   Y^2\\
	&\quad +X\Big[
	(\eta-\xi)
	+(\xi\eta-1)(\mu-\vartheta  )Y
	-\mu\vartheta  (\eta-\xi)Y^2
	\Big]\\
	&\quad-X^2\Big[
	\xi\eta+(\xi\vartheta  +\eta\mu)Y
	+\mu\vartheta   Y^2
	\Big].
	\end{aligned}
	\]
Let $\mathcal P_X=1-X\partial_X$ and $ \mathcal P_Y=1-Y\partial_Y$. Then using $\partial_pX=-\ell_s X$ and $\partial_pY=-\ell_t Y$, we obtain
	\[
	F'(p;\bm\zeta)=\frac{\ell_s\mathcal P_XR_p+\ell_t\mathcal P_YR_p}{XY}
	\quad \mbox{and}\quad F''(p;\bm\zeta)=\frac{\ell_s^2\mathcal P_X^2R_p+2\ell_s\ell_t\mathcal P_X\mathcal P_YR_p+\ell_t^2\mathcal P_Y^2R_p}{XY}.
	\]
	Since
	\begin{equation}\label{partialpG}
	G'(p;\bm\zeta)=\ell_t(Y^{-1}+\mu\vartheta   Y),
	\quad
	G''(p;\bm\zeta)=\ell_t^2(Y^{-1}-\mu\vartheta   Y),
	\end{equation}
	we obtain
	\begin{equation}\label{Hpzeta}
	\begin{aligned}
	\mathcal W(p;\bm\zeta)&=  \ell_s^{2}\left(1+\mu \vartheta   Y^{2}\right) \mathcal{P}_{X}^{2} R \\
	&\quad +\ell_s \ell_t\left[2\left(1+\mu \vartheta   Y^{2}\right) \mathcal{P}_{X} \mathcal{P}_{Y} R-\left(1-\mu \vartheta   Y^{2}\right) \mathcal{P}_{X} R\right] \\
	&\quad  +\ell_t^{2}\left[\left(1+\mu \vartheta   Y^{2}\right) \mathcal{P}_{Y}^{2} R-\left(1-\mu \vartheta   Y^{2}\right) \mathcal{P}_{Y} R\right],
	\end{aligned}
	\end{equation}
	with 
	\begin{equation}\label{PXR}
	\mathcal P_XR
	=1+(\xi\mu+\eta\vartheta  )Y+\xi\eta\mu\vartheta   Y^2+X^2[\xi\eta+(\xi\vartheta  +\eta\mu)Y+\mu\vartheta   Y^2],
	\end{equation}
	\begin{equation}
	\mathcal P_X^2R
	=1+(\xi\mu+\eta\vartheta  )Y+\xi\eta\mu\vartheta   Y^2
	-X^2[\xi\eta+(\xi\vartheta  +\eta\mu)Y+\mu\vartheta   Y^2],
	\end{equation}
	\begin{equation}
	\mathcal P_YR
	=1-\xi\eta\mu\vartheta   Y^2
	+X(\eta-\xi)(1+\mu\vartheta   Y^2)-X^2(\xi\eta-\mu\vartheta   Y^2),
	\end{equation}
	\begin{equation}
	\mathcal P_Y^2R
	=1+\xi\eta\mu\vartheta   Y^2
	+X(\eta-\xi)(1-\mu\vartheta   Y^2)
	-X^2(\xi\eta+\mu\vartheta   Y^2),
	\end{equation}
	\begin{equation}\label{PXPYR}
	\mathcal P_X\mathcal P_YR
	=1-\xi\eta\mu\vartheta   Y^2
	+X^2(\xi\eta-\mu\vartheta   Y^2).
	\end{equation}
	The representation \eqref{Hpzeta} shows that $\mathcal W(p;\bm\zeta)$ is a polynomial of multidegree at most $(1,1,2,2)$ in $(\xi,\eta,\mu,\vartheta  )$.
	Let
	\begin{equation}\label{zto2zm1}
	\widehat{\mathcal W}(p;\bm z):={\mathcal W}(p;2\bm z-\bm 1)\quad \mbox{ with }
	\bm z= 	(z_1,z_2,z_3,z_4)=\tfrac12(1+\xi,1+\eta,1+\mu,1+\vartheta  )\in (0,1)^4.
	\end{equation}
	Set $\bm n=(1,1,2,2)$ and let
	\begin{equation}\label{Bernstein_basis}
	B_{\bm k}^{\bm n}(z)=\prod_{j=1}^4C_{n_j}^{k_j}z_j^{k_j}(1-z_j)^{n_j-k_j}.
	\end{equation}
	By Lemma~\ref{lem:bernstein-positivity}, we have
	\begin{equation}\label{eq:wronskian-bernstein}
	\widehat{\mathcal W}(p;\bm z)=\sum_{\bm 0\le \bm k\le \bm n} d_{\bm k} B_{\bm k}^{\bm n}(z),
	\quad \mbox{with } d_{\bm k}=\ell_s^2\mathcal A_{\bm k}(X,Y)
	+\ell_s\ell_t\mathcal B_{\bm k}(X,Y)+\ell_t^2\mathcal C_{\bm k}(X,Y).
	\end{equation}
	There are $2\cdot2\cdot3\cdot3=36$ coefficients. 
	By Lemma~\ref{lem:H-symmetry}, the simultaneous sign reversal	$\mathsf F\bm\zeta=-\bm\zeta$ corresponds to $\bm z\mapsto\bm 1-\bm z$. By the Bernstein identity $B_{k_j}^{n_j}(1-z_j)=B_{n_j-k_j}^{n_j}(z_j) $  \cite{Farouki2012}, we obtain
	\[
	B_{\bm k}^{\bm n}(\bm 1-\bm z)
	=
	B_{\widehat{\mathsf F}\bm k}^{\bm n}(\bm z), \quad\mbox{with }
	\widehat{\mathsf F}(k_1,k_2,k_3,k_4)=	(1-k_1,1-k_2,2-k_3,2-k_4).
	\]
	Thus, we have
	\[
	\begin{aligned}
	\widehat{\mathcal W}(p;\bm z)
	=\widehat{\mathcal W}(p;\bm 1-\bm z) = \sum_{\bm 0\le \bm k\le \bm n} d_{\bm k} B_{\widehat{\mathsf F}\bm k}^{\bm n}(z) = \sum_{\bm 0\le \bm k\le \bm n} d_{\widehat{\mathsf F}\bm k} B_{\bm k}^{\bm n}(z)
	\end{aligned}
	\]
	Hence, by the uniqueness of the Bernstein expansion, we have $
	d_{\bm k}
	=d_{\widehat{\mathsf F}\bm k}$.
	Likewise, the interchange $\mathsf S(\xi,\eta,\mu,\vartheta)	=(\eta,\xi,\vartheta,\mu)$ corresponds to $\bm z\mapsto(z_2,z_1,z_4,z_3)$. Since $\bm n=(1,1,2,2)$, it follows that
	\[
	B_{\bm k}^{\bm n}(z_2,z_1,z_4,z_3)=B_{\widehat{\mathsf S}\bm k}^{\bm n}(z_1,z_2,z_3,z_4),
	\quad\mbox{with }
	\widehat{\mathsf S}(k_1,k_2,k_3,k_4)
	=(k_2,k_1,k_4,k_3).
	\]
Repeating the preceding argument yields $d_{\bm k}=d_{\widehat{\mathsf S}\bm k}$.
Consequently, $d_{\bm k}
	=d_{\widehat{\mathsf F}\bm k}=d_{\widehat{\mathsf S}\bm k}.$
These symmetries partition the $36$ Bernstein
coefficients into $12$ equivalence classes:
	\[
	\begin{aligned}
	d_{0000} &= d_{1122}, & d_{0001} &= d_{0010} = d_{1112} = d_{1121}, & d_{0002} &= d_{0020} = d_{1102} = d_{1120},\\
	d_{0011} &= d_{1111}, & d_{0012} &= d_{0021} = d_{1101} = d_{1110}, & d_{0022} &= d_{1100},\\
	d_{0100} &= d_{0122} = d_{1000} = d_{1022}, & d_{0101} &= d_{0112} = d_{1010} = d_{1021}, & d_{0102} &= d_{1020},\\
	d_{0110} &= d_{0121} = d_{1001} = d_{1012}, & d_{0111} &= d_{1011}, & d_{0120} &= d_{1002}.
	\end{aligned}
	\]
	The twelve lexicographically minimal representatives are listed in Table~\ref{tab:T3-all-12}. For example, using  $\bm n=(1,1,2,2)$ and \eqref{zto2zm1}--\eqref{eq:wronskian-bernstein}, we have 
	\[
	\begin{aligned}
	d_{0000}& = \widehat{\mathcal W}(p;\bm 0) = {\mathcal W}(p;-\bm 1),\\
	d_{0001}& = (\mathrm{id}+\partial_{z_4}/2)\widehat{\mathcal W}(p;\bm z)|_{\bm z = \bm0} =(\mathrm{id}+\partial_{\vartheta}){\mathcal W}(p;\bm\zeta)|_{\bm\zeta = -\bm1}.\end{aligned}
	\]
	Similarly,
	\[
	\begin{aligned}
	d_{0002}&  = {\mathcal W}(p;-1,-1,-1,1), & d_{0011}& =(\mathrm{id}+\partial_{\mu})(\mathrm{id}+\partial_{\vartheta  }){\mathcal W}(p;\bm\zeta)|_{\bm\zeta = -\bm 1} \\
	d_{0012}&  =(\mathrm{id}+\partial_{\mu}){\mathcal W}(p;\bm\zeta)|_{\bm\zeta = (-1,-1,-1,1)}, &
	d_{0022}& = {\mathcal W}(p;-1,-1,1,1) \\
	d_{0100}& = {\mathcal W}(p;-1,1,-1,-1),&d_{0101}&  =(\mathrm{id}+\partial_{\vartheta}){\mathcal W}(p;\bm\zeta)|_{\bm\zeta = (-1,1,-1,-1)},\\
	d_{0102}&  = {\mathcal W}(p;-1,1,-1,1),&
	d_{0110}&  =(\mathrm{id}+\partial_{\mu}){\mathcal W}(p;\bm\zeta)|_{\bm\zeta = (-1,1,-1,-1)}\\
	d_{0111}&  =(\mathrm{id}+\partial_{\mu})(\mathrm{id}+\partial_{\vartheta}){\mathcal W}(p;\bm\zeta)|_{\bm\zeta = (-1,1,-1,-1)},&
	d_{0120}&  = {\mathcal W}(p;-1,1,1,-1),
	\end{aligned}
	\]
	The twelve representative coefficients are obtained explicitly from \eqref{Hpzeta}--\eqref{PXPYR}.
	
	\begin{table}[!htbp]
		\centering\small
        \begin{threeparttable}
        \caption{An exact four-contrast Bernstein certificate for the normalized Wronskian. The $36$ coefficients are covered by $12$ symmetry orbits. The two exceptional rows are $0002$ and $0102$.}\label{tab:T3-all-12}
		\renewcommand{\arraystretch}{1.16}
		\begin{tabular}{@{}cllll@{}}
			\toprule
			 & representative $\bm k$ & $\mathcal A_{\bm k}$ & $\mathcal B_{\bm k}$ & $\mathcal C_{\bm k}$\\
			\midrule
			1 & $0000$ & $(1-X^2)(1+Y)^2(1+Y^2)$ & $(1+X^2)(1-Y)^3(1+Y)$ & $4Y^2(1-X^2)$\\
			2 & $0001$ & $(1-X^2)(1-Y^2)(1+Y+Y^2)$ & $(1+X^2)(1-Y)^2(1+Y+Y^2)$ & $0$\\
			3 & $0002$ & $(1-X^2)(1-Y^2)^2$ & $(1+X^2)(1-Y^4)$ & $-4Y^2(1-X^2)$\\
			4 & $0011$ & $(1-X^2)(1+Y^4)$ & $(1+X^2)(1-Y^4)$ & $0$\\
			5 & $0012$ & $(1-X^2)(1-Y^2)(1-Y+Y^2)$ & $(1+X^2)(1+Y)^2(1-Y+Y^2)$ & $0$\\
			6 & $0022$ & $(1-X^2)(1-Y)^2(1+Y^2)$ & $(1+X^2)(1-Y)(1+Y)^3$ & $4Y^2(1-X^2)$\\
			7 & $0100$ & $(1+X^2)(1-Y^2)(1+Y^2)$ & $(1-X^2)(Y^4+6Y^2+1)$ & $0$\\
			8 & $0101$ & $(1+X^2)(1+Y)^2(1-Y+Y^2)$ & $(1-X^2)(1-Y^2)(1-Y+Y^2)$ & $0$\\
			9 & $0102$ & $(1+X^2)(1-Y)(1+Y)^3$ & $(1-X^2)(1+Y)^2(Y^2-4Y+1)$ & $0$\\
			10 & $0110$ & $(1+X^2)(1-Y)^2(1+Y+Y^2)$ & $(1-X^2)(1-Y^2)(1+Y+Y^2)$ & $0$\\
			11 & $0111$ & $(1+X^2)(1-Y^2)(1+Y^2)$ & $(1-X^2)(1+Y^4)$ & $0$\\
			12 & $0120$ & $(1+X^2)(1-Y)^3(1+Y)$ & $(1-X^2)(1-Y)^2(Y^2+4Y+1)$ & $0$\\
			\bottomrule
		\end{tabular}
        \end{threeparttable}
	\end{table}
	
Table~\ref{tab:T3-all-12} indicates that ten of the twelve representatives are positive for $0<X,Y<1$. Only the cases $\bm k=(0,0,0,2)$ and $\bm k=(0,1,0,2)$ require further analysis.
	Put $U=\ell_s p>0$, and $V=\ell_t p>0$. In the first case, we have
	\[
	d_{0002}=\ell_s^2(1-X^2)(1-Y^2)^2+\ell_s\ell_t (1+X^2)(1-Y^4)
	-4\ell_t^2Y^2(1-X^2).
	\]
	The negative term is strictly dominated by the middle term, since
	\[
	\frac{\ell_s\ell_t (1+X^2)(1-Y^4)}{4\ell_t^2Y^2(1-X^2)} = \frac{\ell_s}{\ell_t} \frac{1+X^2}{1-X^2} \frac{ 1-Y^4}{4 Y^2}
	=\big(U\coth U\big)\frac{\sinh(2V)}{2V}>1.
	\]
	For the second exceptional coefficient,
	\[
	\begin{aligned}
	d_{0102}
	&=\ell_s^2(1+X^2)(1-Y)(1+Y)^3+\ell_s\ell_t (1-X^2)(1+Y)^2(Y^2-4Y+1)\\
	&=\ell_s  (1-X^2)(1+Y)^2\big[\ell_s\coth U(1-Y^2)
	+\ell_t(Y^2-4Y+1)\big]>0.
	\end{aligned}
	\]
	Indeed $U\coth U>1$ and
	\[
	1-Y^2+V(Y^2-4Y+1)
	=2Y\big[\sinh V-V+V(\cosh V-1)\big]>0.
	\]
	Thus all twelve orbit representatives, and hence all
	36 Bernstein coefficients, are strictly positive.
	Since every tensor-product Bernstein basis function
	is strictly positive in the interior of the contrast
	cube, Lemma~\ref{lem:bernstein-positivity} yields
	$\mathcal W>0$.
\end{proof}

\subsection{Global uniqueness for three-layer conductivities}\label{subsec:three-layer-global}

By combining Lemma \ref{lem:Wronskian} with Theorem~\ref{Conditional_uniqueness}, we obtain the uniqueness for three-layer conductivities.

\begin{thm}\label{thm:T3-global-uniqueness}
	For any fixed radii $r_1>r_2>r_3>0$ and any positive integers $1\leq p_1<p_2<p_3$, the map $
	Q_I:\mathcal P_3\rightarrow\mathbb R^3$, $I=(p_1,p_2,p_3)$, 
	is injective. Moreover, the Jacobian of $Q_I$ is invertible. 
%	Moreover, for every $\sg^\dagger\in\mathcal P_3$, the objective $f_Q(\sg)$
%	has $\sg^\dagger$ as its unique critical point in $\mathcal P_3$.
\end{thm}
\begin{proof}[\bf Proof]
	By \eqref{partialpG}, we have $G'(p)>0$ for every $p>0$. For $p_1<p_2<p_3$, let $g_i=G(p_i)$, so $g_1<g_2<g_3$.  Let $\varphi=F\circ G^{-1}.$ By Lemma~\ref{lem:Wronskian}, we have
	\[
	\varphi''(G(p))=\frac{F''(p)G'(p)-F'(p)G''(p)}{G'(p)^3}>0.
	\]
	Then for any $1\leq p_1<p_2<p_3$, 
	\begin{equation}\label{eq:three-point-negative}
	\begin{aligned}
	&\det
	\begin{pmatrix}
	F(p_1)&G(p_1)&1\\
	F(p_2)&G(p_2)&1\\
	F(p_3)&G(p_3)&1
	\end{pmatrix} = \det
	\begin{pmatrix}
	\varphi(g_1)&g_1&1\\
	\varphi(g_2)&g_2&1\\
	\varphi(g_3)&g_3&1
	\end{pmatrix}\\
	&=(g_2-g_1)(g_3-g_2)
	\left[
	\frac{\varphi(g_2)-\varphi(g_1)}
	{g_2-g_1}
	-
	\frac{\varphi(g_3)-\varphi(g_2)}
	{g_3-g_2}
	\right]<0.
	\end{aligned}
	\end{equation}
	Combining \eqref{eq:three-point-negative} with the positive	scalar factor \eqref{eq:T-D} and \eqref{eq:D-FG} proves $\det T_I<0$ for every pair $\sg ,\widetilde\sg \in\mathcal P_3$. The desired global injectivity and uniqueness of the critical point follow from Theorem~\ref{Conditional_uniqueness}.
\end{proof}

\begin{rem}
	For $N\leq 3$, the global injectivity of $Q_I$ and the invertibility of its Jacobian at every point in $\mathcal P_N$ imply that, for every $\bm\sigma^\dagger\in\mathcal P_N$, the functional
	$
	f_Q(\bm\sigma)
	=\|Q_I(\bm\sigma)-Q_I(\bm\sigma^\dagger)\|_2^2
	$
	has $\bm\sigma^\dagger$ as its unique critical point in $\mathcal P_N$.
\end{rem}

\section{Nonuniqueness for four and higher layers}
\label{sec:noninjectivity-allN-x}

Now we show that square-modal injectivity may fail for every $N\geq4$ and every prescribed set of $N$ distinct positive Fourier orders: for each $N\geq 4$, we can construct a strictly nested geometry for which two distinct positive conductivity profiles have identical modal data. The argument proceeds by establishing a change of sign in the Jacobian determinant for four layers, propagating this property to arbitrarily many layers, and applying invariance of domain.

Throughout, let $R_j=r_j^2$ and choose the normalization $R_1=1$. For an $N$-layer configuration $1=R_1>R_2>\cdots>R_N>0$,  the matrix \eqref{eq:Mp} takes the form
\begin{equation}\label{eq:noninj-original-Mp}
M_p^{[N]}(\bm\beta)
=\bigl(m_{ij}^{(p)}(\bm\beta)\bigr)_{i,j=1}^N,
\quad
m_{ij}^{(p)}(\bm\beta)=
\begin{cases}
(R_j/R_i)^p,&i<j,\\
-\beta_i,&i=j,\\
-1,&i>j.
\end{cases}
\end{equation}
Set $\ee_N=(1,\ldots,1)^T\in\mathbb R^N$ and $\bm v_p^{[N]}=(R_1^p,\ldots,R_N^p)^T$. The corresponding order-$p$ response is
\[
q_p^{[N]}(\bm\beta)
=(\bm v_p^{[N]})^T
\bigl(M_p^{[N]}(\bm\beta)\bigr)^{-1}\ee_N.
\]
The superscript $[N]$ indicates the number of layers and facilitates the inductive argument below. 
For an ordered tuple $I=(p_1,\ldots,p_N)$, we define
\[
 Q_I^{[N]}(\bm\beta)
=\bigl(q_{p_1}^{[N]}(\bm\beta),\ldots,
q_{p_N}^{[N]}(\bm\beta)\bigr)^T,
\quad
J_I^{[N]}(\bm\beta)
=D_{\bm\beta} Q_I^{[N]}(\bm\beta).
\]
Thus $ Q_I^{[N]}(\bm\beta(\sg))=Q_I(\sg)$ for the prescribed $N$-layer geometry.

We work in the connected, open contrast chamber $
\mathcal X_N=(-\infty,-1)^2\times(1,\infty)^{N-2}$.
The change of variables in \eqref{eq:noninj-x-coordinates} is an analytic diffeomorphism from the conductivity chamber
\begin{equation}\label{eq:noninj-sigma-chamber}
\mathcal C_N
=\bigl\{\sg\in\mathcal P_N:
0<\sigma_2<\sigma_1<1,\quad
\sigma_2<\sigma_3<\cdots<\sigma_N\bigr\}
\end{equation}
onto $\mathcal X_N$. Indeed, the inverse transformation is given by \eqref{eq:noninj-x-coordinates}. Then injectivity of $Q_I$ on $\mathcal C_N$ is equivalent to that of $ Q_I^{[N]}$ on $\mathcal X_N$.

First we show the existence of two conductivity profiles in the same connected parameter region at which the Jacobian determinant of the four-layer modal response map has opposite nonzero signs.

\begin{lem}\label{lem:noninj-four-layer-x}
	Let $I=(p_1,p_2,p_3,p_4)$ with $1\le p_1<p_2<p_3<p_4$. For the squared radii
	\begin{equation}\label{eq:noninj-four-radii}
	(R_1,R_2,R_3,R_4)=(1,e^{-t},e^{-2t},e^{-4t}),
	\quad t>0,
	\end{equation}
	consider the curve
	\begin{equation}\label{eq:noninj-xa}
	\bm\beta(a)=(-a^{-1},-a^{-1},a^{-1},a^{-1}),
	\quad 0<a<1.
	\end{equation}
	For every fixed $a\in(0,1)$, as $t\to0^+$,
	\begin{equation}\label{eq:noninj-four-asymptotic}
	\det J_I^{[4]}(\bm\beta(a))
	=V_I t^6\frac{4a^8P(a)}{(1-a^2)^8}
	+O(t^7),
	\quad
	V_I=\prod_{1\le i<j\le4}(p_j-p_i)>0,
	\end{equation}
	with $	P(a)=a^6-5a^4-a^2+1$.
	Consequently, there exist $a_+,a_-\in(0,1)$ and $t_0>0$ small enough such that
	\[
	\det J_I^{[4]}(\bm\beta(a_+))>0,
	\quad
	\det J_I^{[4]}(\bm\beta(a_-))<0
	\quad\text{for }0<t<t_0.
	\]
\end{lem}

\begin{proof}[\bf Proof]
	\noindent\textbf{Step 1: Rational representation of the Jacobian.}
	For the radii in \eqref{eq:noninj-four-radii}, put $z=e^{-pt}$.	Then \eqref{eq:noninj-original-Mp} becomes
	\begin{equation}\label{eq:noninj-aux-matrix}
	\mathsf M(\bm\beta;z)
	=\begin{pmatrix}
	-\beta_1&z&z^2&z^4\\
	-1&-\beta_2&z&z^3\\
	-1&-1&-\beta_3&z^2\\
	-1&-1&-1&-\beta_4
	\end{pmatrix},
	\quad
	\bm w(z)=(1,z,z^2,z^4)^T.
	\end{equation}
	Let
	$f(z,\bm\beta)
	=\bm w(z)^T\mathsf M(\bm\beta;z)^{-1}\ee_4$.
	Along the curve \eqref{eq:noninj-xa}, let
	$\mathsf M_a(z)=\mathsf M(\bm\beta(a);z)$. Using \eqref{pMpj}, we have 
	\begin{equation}\label{Phijza}
	\Phi_j(z,a):=\left.\partial_{\beta_j}f(z,\bm\beta)
	\right|_{\bm\beta=\bm\beta(a)}=\frac{[\bm w(z)^T \mathsf M_a^*(z)]_j
		[\mathsf M_a^*(z) \ee_4]_j}{\(\det \mathsf M_a(z)\)^2}.
	\end{equation}
	Set
	\[
	\begin{aligned}
	L(z,a)&=1-a^2(z^3-z^2+z),&
	K(z,a)&=a(z^4+z^2-z-a^2z^3),\\
	E(z,a)&=1+a^2z^2,&	
	W(z,a)&=a(z^3+z),
	\\
	D(z,a)&=1-a^2z^4-a^2z^3+a^4z^3.& &
	\end{aligned}
	\]
Then direct computation yields
	\[
	\begin{aligned}
	\det\mathsf M_a(z)&=\frac{D(z,a)}{a^4},\\
	\bm w(z)^T\mathsf M_a^*(z)
	&=\frac1{a^3}\bigl(
	L-K,\ z(a-1)(W-E),\ z^2(a-1)^2(az^2-1),\
	-z^4(a-1)^2(a+1)\bigr),\\
	\mathsf M^*_a(z)\,\ee_4
	&=\frac1{a^3}\bigl(
	L+K,\ (a+1)(W+E),\ -(a+1)^2(az^2+1),\
	(a-1)(a+1)^2\bigr)^T.
	\end{aligned}
	\]
	Therefore, we can obtain
	\begin{equation}\label{eq:noninj-rational-derivatives}
	\begin{aligned}
	\Phi_1(z,a)&=\frac{a^2(L^2-K^2)}{D^2},&
	\Phi_2(z,a)&=\frac{a^2z(1-a^2)(E^2-W^2)}{D^2},\\
	\Phi_3(z,a)&=\frac{a^2z^2(1-a^2)^2(1-a^2z^4)}{D^2},&
	\Phi_4(z,a)&=\frac{a^2z^4(1-a^2)^3}{D^2}.
	\end{aligned}
	\end{equation}
	Since  $D(1,a)=(1-a^2)^2>0$ for $0<a<1$, all four functions are analytic near $z=1$.
	
	\medskip\noindent\textbf{Step 2: The Taylor determinant.} We define the $4\times4$ matrix
	\begin{equation}\label{eq:noninj-C}
	C_{kj}(a)=\left.\frac1{k!}\partial_z^k
	\partial_{\beta_j}f(z,\bm\beta)
	\right|_{z=1,\,\bm\beta=\bm\beta(a)},
	\quad k=0,1,2,3,\quad j=1,\ldots,4.
	\end{equation}
	Put $\theta=a^2$ and $\delta=1-\theta$. By \eqref{eq:noninj-rational-derivatives}, $\Phi_j(z,a)=a^2\mathcal N_j(z,\theta)/D(z,a)^2$, with
	\begin{equation}\label{eq:noninj-Npoly}
	\begin{aligned}
	\mathcal N_1(z,\theta)
	&=\bigl[1-\theta(z^3-z^2+z)\bigr]^2
	-\theta\bigl[z^4+z^2-z-\theta z^3\bigr]^2,\\
	\mathcal N_2(z,\theta)
	&=z\delta\bigl[(1+\theta z^2)^2
	-\theta(z^3+z)^2\bigr],\quad 
	\mathcal N_3(z,\theta)=z^2\delta^2(1-\theta z^4), \quad 
	\mathcal N_4(z,\theta)=z^4\delta^3.
	\end{aligned}
	\end{equation}
	Let
	\begin{equation}\label{eq:noninj-Bdef}
	B_{kj}(\theta)
	=\left.\frac1{k!}\partial_z^k\mathcal N_j(z,\theta)
	\right|_{z=1},
	\quad k=0,1,2,3,\quad j=1,\ldots,4.
	\end{equation}
	Expanding $D(z,a)^{-2}=\sum_{k\ge0}b_k(z-1)^k$ with $b_0=D(1,a)^{-2}=\delta^{-4}$, the Cauchy product gives
	\[
	C(a)=a^2
	\begin{pmatrix}
	b_0&0&0&0\\
	b_1&b_0&0&0\\
	b_2&b_1&b_0&0\\
	b_3&b_2&b_1&b_0
	\end{pmatrix}B(\theta).
	\]
	It follows that
	\begin{equation}\label{eq:noninj-CB-determinant}
	\det C(a)=a^8b_0^4\det B(\theta)
	=\frac{a^8\det B(\theta)}{\delta^{16}}.
	\end{equation}
	By combining \eqref{eq:noninj-Npoly} with \eqref{eq:noninj-Bdef}, we have
	\[
	B(\theta)=\begin{pmatrix}
	\delta^3&\delta^3&\delta^3&\delta^3\\
	2\theta\delta(3\theta-7)&\delta(5\theta^2-14\theta+1)
	&2\delta^2(1-3\theta)&4\delta^3\\
	\theta\delta(15\theta-43)&2\theta\delta(5\theta-19)
	&\delta^2(1-15\theta)&6\delta^3\\
	4\theta(-5\theta^2+23\theta-20)&2\theta\delta(5\theta-27)
	&-20\theta\delta^2&4\delta^3
	\end{pmatrix}.
	\]
	Now we replace its columns successively by $(B_{:,1},B_{:,2}-B_{:, 1},	B_{:, 3}-B_{:, 2},B_{:, 4}-B_{:, 3})$, where $B_{:,j}$ denotes the $j$-th column of the matrix $B$. This determinant-preserving transformation makes the first row	$(\delta^3,0,0,0)$. Expanding the determinant along the first row yields
	\begin{equation}\label{eq:noninj-reduced-U}
	\det B(\theta)=\delta^6\det U(\theta),
	\quad\mbox{with }
	U(\theta)=\begin{pmatrix}
	\delta^2(\theta+1)&\theta^2+6\theta+1&2(\theta+1)\\
	5\theta\delta^2&5\theta^2+22\theta+1&9\theta+5\\
	2\theta(5\theta^2-14\theta+13)&2\theta(5\theta+17)
	&4(4\theta+1)
	\end{pmatrix}.
	\end{equation}
	Then direct computation gives 
	\begin{align}\label{eq:noninj-Udet}
	\det U(\theta)
	&=4-12\theta-8\theta^2+40\theta^3-28\theta^4+4\theta^5\notag\\
	&=4(1-\theta)^2(\theta^3-5\theta^2-\theta+1).
	\end{align}
	By combining the identities \eqref{eq:noninj-CB-determinant},	\eqref{eq:noninj-reduced-U} and \eqref{eq:noninj-Udet}, we obtain the exact identity
	\[
	\det C(a)=\frac{4a^8(a^6-5a^4-a^2+1)}{(1-a^2)^8}=\frac{4a^8P(a)}{(1-a^2)^8}.
	\]

	\medskip\noindent\textbf{Step 3: Newton interpolation and the Jacobian asymptotics.}
	For fixed $a\in(0,1)$ and $1\le p_1<p_2<p_3<p_4$, let
	\[
	\bm\Phi(z,a)
	=\(\Phi_1(z,a),\ldots,\Phi_4(z,a)\),
	\quad z_i=e^{-p_it},\quad i=1,\ldots,4.
	\]
	Then $1>z_1>z_2>z_3>z_4>0$ and
	\begin{equation}\label{eq:noninj-exp-Jrows}
	J_I^{[4]}(\bm\beta(a))
	=\begin{pmatrix}
	\bm\Phi(z_1,a)\\
	\bm\Phi(z_2,a)\\
	\bm\Phi(z_3,a)\\
	\bm\Phi(z_4,a)
	\end{pmatrix}.
	\end{equation}
	Use componentwise divided differences, with the convention
	\[
	\bm\Phi[z_i,z_j]
	=\frac{\bm\Phi(z_j,a)-\bm\Phi(z_i,a)}{z_j-z_i},
	\quad
	\bm\Phi[z_1,z_2,z_3]
	=\frac{\bm\Phi[z_2,z_3]-\bm\Phi[z_1,z_2]}
	{z_3-z_1}.
	\]
	Let $\mathcal V_I(t,a)$ be the matrix with rows	$\bm\Phi[z_1]$, $\bm\Phi[z_1,z_2]$,	$\bm\Phi[z_1,z_2,z_3]$, and	$\bm\Phi[z_1,z_2,z_3,z_4]$. The Newton interpolation formula \cite{} gives the exact factorization
	\[
	J_I^{[4]}(\bm\beta(a))=\mathcal T_I(t)\,\mathcal V_I(t,a),
	\quad\mbox{with }
		\mathcal T_I(t)=\begin{pmatrix}
	1&0&0&0\\
	1&z_2-z_1&0&0\\
	1&z_3-z_1&(z_3-z_1)(z_3-z_2)&0\\
	1&z_4-z_1&(z_4-z_1)(z_4-z_2)
	&(z_4-z_1)(z_4-z_2)(z_4-z_3)
	\end{pmatrix}.
	\]
	Since $\mathcal T_I(t)$ is lower triangular,
	\begin{equation}\label{eq:noninj-newton-determinant}
	\det J_I^{[4]}(\bm\beta(a))
	=\left[\prod_{1\le i<j\le4}(z_j-z_i)\right]
	\det\mathcal V_I(t,a).
	\end{equation}
	By the analyticity of $\bm\Phi(\cdot,a)$ near $z=1$, we have the Taylor expansion
	\begin{equation}\label{PhizaC}
	\bm\Phi(z,a)
	=\sum_{m=0}^{\infty}C_{m,:}(a)(z-1)^m,
	\quad \mbox{with }C_{m,:}(a)=\frac{1}{m!}\partial_z^m\bm\Phi(1,a),
	\quad m\geq0,	
    \end{equation}
	which extends the notation in \eqref{eq:noninj-C}. For $g_m(z)=(z-1)^m$, its $k$-th order divided difference at the nodes $z_1,\ldots,z_{k+1}$ satisfies
	\[
	g_m[z_1,\ldots,z_{k+1}]=
	\begin{cases}
	0, & m<k,\\
	1, & m=k,\\
	O(t^{m-k}), & m>k,
	\end{cases}
	\]
	since $z_i-1=O(t)$ for each fixed $i$.
	Using the $k$-th order divided difference on \eqref{PhizaC} and the convergence	of the Taylor series, we obtain
	\[
	\bm\Phi[z_1,\ldots,z_{k+1}]=\frac{1}{k!}\partial_z^k\bm\Phi(1,a)+O(t)=C_{k,:}(a)+O(t), \quad k=0,1,2,3.
	\]
	Consequently,
	\[
		\mathcal V_I(t,a)=C(a)+O(t)\quad\mbox{and}
	\quad
	\det\mathcal V_I(t,a)=\det C(a)+O(t).
	\]
	Moreover, $z_j-z_i=-(p_j-p_i)t+O(t^2)$ for $i<j$. Since there are six pairs,
	\[
	\prod_{1\le i<j\le4}(z_j-z_i)
	=(-t)^6\prod_{1\le i<j\le4}(p_j-p_i)+O(t^7)
	=V_I t^6+O(t^7).
	\]
	Substituting the identity into \eqref{eq:noninj-newton-determinant} gives
	\[
	\det J_I^{[4]}(\bm\beta(a))
	=V_I t^6\det C(a)+O(t^7)
	=V_I t^6\frac{4a^8P(a)}{(1-a^2)^8}+O(t^7).
	\]
Since $P(0)=1$, $P(1) = -4$, and 
$P'(a) = 6a^5-20a^3-2a=2a(3a^4-10a^2-1)<0$ for any $ a\in(0,1)$,
	we can conclude that there exist $a_+,a_-\in(0,1)$ and $t_0>0$ small enough such that
	\[
		\det J_I^{[4]}(\bm\beta(a_+))>0,
	\quad
	\det J_I^{[4]}(\bm\beta(a_-))<0
	\quad\text{for }0<t<t_0.
	\]
	This completes the proof of the lemma.
\end{proof}

%\subsection{Propagation of Jacobian sign changes to higher layers}

Next we establish an exact formula for the influence of adding an innermost layer on the modal response map, which allows the Jacobian sign-change property to be propagated from $N$ layers to $N+1$ layers.

\begin{lem}\label{lem:noninj-attachment-x}
	Let $N\ge4$, fix an $N$-layer geometry $1=R_1>\cdots>R_N>0$, and let $\bm\sigma\in\mathcal P_N$.
	We add an innermost interface at squared radius $R_{N+1}=\varepsilon\in(0,R_N)$ with $\sigma_{N+1}$ and let  $\beta_{N+1}=\frac{\sigma_{N+1}+\sigma_{N}}{\sigma_{N+1}-\sigma_{N}}\in(-\infty,-1)\cup(1,\infty)$.
	For each positive Fourier order $p$, set
	\[
	\bm h_p^{[N]}=(R_1^{-p},\ldots,R_N^{-p})^T,\quad 
	d_p=\ee_N^T\(M_p^{[N]}\)^{-1}\bm h_p^{[N]},
	\quad
	\mathcal K_p^{[N]}
	=\frac{\prod_{j=1}^N(\beta_j^2-1)}
	{\(\det M_p^{[N]}\)^2}>0.
	\]
	Then the responses satisfy the exact identity
	\begin{equation}\label{eq:noninj-schur-exact}
	q_p^{[N+1]}=q_p^{[N]}-\frac{\varepsilon^p\mathcal K_p^{[N]}}{\beta_{N+1}-\varepsilon^pd_p}.
	\end{equation}
	In particular, for $\varepsilon>0$ small enough
	\begin{equation}\label{eq:noninj_exact}
	\partial_{\beta_j}q_p^{[N+1]}=
	\begin{cases}
	\ds
	\partial_{\beta_j}q_p^{[N]}+O(\varepsilon^p), & j=1,\ldots,N,\\
	\nm
	\ds \frac{\varepsilon^p\mathcal K_p^{[N]}}
	{(\beta_{N+1}-\varepsilon^pd_p)^2}>0, & j=N+1,
	\end{cases}
	\end{equation}
	If $I=(p_1,\ldots,p_{N+1})$ with
	$p_1<\cdots<p_{N+1}$ and $I'=(p_2,\ldots,p_{N+1})$, then for $\varepsilon>0$ small enough,
	\begin{equation}\label{eq:noninj-det-lift}
	\det J_I^{[N+1]}=(-1)^{N}\varepsilon^{p_1}\frac{\mathcal K_{p_1}^{[N]}}{\beta_{N+1}^2}\det J_{I'}^{[N]}+o(\varepsilon^{p_1}).
	\end{equation}
\end{lem}

\begin{proof}[\bf Proof]
	The matrix \eqref{eq:noninj-original-Mp} has the block form
	\[
	M_p^{[N+1]}
	=\begin{pmatrix}
	M_p^{[N]}&\varepsilon^p\bm h_p^{[N]}\\
	-\ee_N^T&-\beta_{N+1}
	\end{pmatrix},
	\quad
	\bm v_p^{[N+1]}=
	\begin{pmatrix}\bm v_p^{[N]}\\\varepsilon^p\end{pmatrix}.
	\]
	Let	$\bm\psi_p=(\bm\psi_p',\psi_{p,N+1})^T=(M_p^{[N+1]})^{-1}\ee_{N+1}$.
	The block system is
	\[
	M_p^{[N]}\bm\psi_p'+\varepsilon^p\bm h_p^{[N]}\psi_{p,N+1}=\ee_N,
	\quad
	-\ee_N^T\bm\psi_p'-\beta_{N+1}\psi_{p,N+1}=1.
	\]
	Solving for the two blocks gives
	\[
	\bm\psi_p'=(M_p^{[N]})^{-1}\ee_N-\varepsilon^p(M_p^{[N]})^{-1}\bm h_p^{[N]}\,\psi_{p,N+1}
	\quad\mbox{and}\quad
	\psi_{p,N+1}=-\frac{1+\ee_N^T(M_p^{[N]})^{-1}\ee_N}{\beta_{N+1}-\varepsilon^pd_p}.
	\]
	With $c_p=1+\ee_N^T(M_p^{[N]})^{-1}\ee_N$,
	we obtain
	\begin{equation}\label{eq:noninj-schur-intermediate}
	q_p^{[N+1]}=q_p^{[N]}-\frac{\varepsilon^pc_p\(1-\(\bm v_p^{[N]}\)^T(M_p^{[N]})^{-1}\bm h_p^{[N]}\)}{\beta_{N+1}-\varepsilon^pd_p}.
	\end{equation}
	By Cauchy’s formula for the determinant of a rank-one perturbation \cite[identity (0.8.5.11)]{HJMA2013}, we have
	\[
	c_p=\frac{\det\(M_p^{[N]}+\ee_N\ee_N^T\)}{\det M_p^{[N]}}\quad\mbox{and}
	\quad
	1-\(\bm v_p^{[N]}\)^T\(M_p^{[N]}\)^{-1}\bm h_p^{[N]}
	=\frac{\det\(M_p^{[N]}-\bm h_p^{[N]}\(\bm v_p^{[N]}\)^T\)}{\det M_p^{[N]}}.
	\]
	The matrix $M_p^{[N]}+\ee_N\ee_N^T$ is upper triangular, with diagonal entries $1-\beta_j$; the matrix $M_p^{[N]}-\bm h_p^{[N]}(\bm v_p^{[N]})^T$ is lower triangular, with diagonal entries $-1-\beta_j$. Hence
	\[
	\begin{aligned}
	c_p\(1-\(\bm v_p^{[N]}\)^T\(M_p^{[N]}\)^{-1}\bm h_p^{[N]}\)
	&=\frac{\prod_{j=1}^N(\beta_j^2-1)}
	{\(\det M_p^{[N]}\)^2}
	=\mathcal K_p^{[N]}>0.
	\end{aligned}
	\]
	Substituting this factorization into \eqref{eq:noninj-schur-intermediate} proves the identity \eqref{eq:noninj-schur-exact}. Differentiating the formula \eqref{eq:noninj-schur-exact} with respect	to each of the contrast parameters $\beta_j$, $j=1,2,\ldots,N+1,$ proves \eqref{eq:noninj_exact}.
	To obtain the Jacobian asymptotics, we expand $\det J_I^{[N+1]}$ along its last column. For each row $i$,
	\[
	\partial_{\beta_{N+1}}q_{p_i}^{[N+1]}
	=\varepsilon^{p_i}
	\left(\frac{\mathcal K_{p_i}^{[N]}}{\beta_{N+1}^2}+o(1)\right).
	\]
	By \eqref{eq:noninj_exact}, the minor obtained by deleting row $i$ and the last column converges to the minor of the $N$-layer Jacobian.	Because $p_1<\cdots<p_{N+1}$, the first-row term has the unique lowest power $\varepsilon^{p_1}$. Therefore, we can obtain 
	\[
	\det J_I^{[N+1]}=(-1)^{1+(N+1)}\varepsilon^{p_1}\frac{\mathcal K_{p_1}^{[N]}}{\beta_{N+1}^2}\det J_{I'}^{[N]}+o(\varepsilon^{p_1}).
	\]
This completes the proof of the lemma.
\end{proof}

%\subsection{Noninjectivity for arbitrary numbers of layers}

By combining the four-layer construction with the preceding inductive argument, we establish the failure of square-modal injectivity for every $N\geq4$ by means of invariance of domain.

\begin{thm}\label{thm:noninj-allN}
	For every integer $N\ge4$ and every ordered tuple $I=(p_1,\ldots,p_N)$ with $1\le p_1<\cdots<p_N$, there exist strictly nested squared radii $1=R_1>\cdots>R_N>0$ such that the square-modal forward map
	$Q_I:\mathcal C_N\rightarrow\mathbb R^N$
	is not injective. Equivalently, for these radii there are two distinct conductivity vectors $\sg,\widetilde\sg\in\mathcal C_N$ satisfying
	\[
	Q_I(\sg)=Q_I(\widetilde\sg).
	\]
%	The noninjectivity holds also for the corresponding vector of $N$ Neumann-to-Dirichlet modal eigenvalues $\Lambda_I$.
\end{thm}

\begin{proof}[\bf Proof]
	We prove by induction the stronger assertion that, for each	$N\ge4$ and each admissible $I$, some fixed $N$-layer geometry admits two points in the same connected chamber $\mathcal X_N$ at which $\det J_I^{[N]}$ is nonzero and has opposite signs.	The base case $N=4$ is Lemma~\ref{lem:noninj-four-layer-x}.
	
	Suppose the assertion holds for $N\ge4$ and every ordered $N$-tuple of distinct positive Fourier orders. Given  $I=(p_1,\ldots,p_{N+1})$, we use the induction hypothesis on $I'=(p_2,\ldots,p_{N+1})$. This provides an $N$-layer geometry	$1=R_1>\cdots>R_N>0$ and $\bm\beta^+,\bm\beta^-\in\mathcal X_N$ such that
	\[
	\det J_{I'}^{[N]}(\bm\beta^+)
	\det J_{I'}^{[N]}(\bm\beta^-)<0.
	\]
	Fix $\beta_{N+1}=2$ at both points and append an innermost squared radius $R_{N+1}=\varepsilon$. By Lemma~\ref{lem:noninj-attachment-x},
	\[
	\begin{aligned}
	\det J_I^{[N+1]}(\bm\beta^\pm,2)
	=(-1)^{N}\varepsilon^{p_1}
	\frac{\mathcal K_{p_1}^{[N]}(\bm\beta^\pm)}{4}
	\det J_{I'}^{[N]}(\bm\beta^\pm)+o(\varepsilon^{p_1}).
	\end{aligned}
	\]
	Since both $\mathcal K_{p_1}^{[N]}(\bm\beta^\pm)$ are strictly positive, one sufficiently small $\varepsilon\in(0,R_N)$ preserves the opposite signs at	$(\bm\beta^\pm,2)\in\mathcal X_{N+1}$. This proves the inductive assertion.
	
	Now suppose, to obtain a contradiction, that $ Q_I^{[N]}:\mathcal X_N\to\mathbb R^N$ is injective. By invariance of the domain, it is a homeomorphism onto its image.
	Such a homeomorphism has constant local orientation on the connected set $\mathcal X_N$, and its orientation at a point where the Jacobian is invertible is the sign of $\det J_I^{[N]}$ there \cite{Deimling_1985}. This contradicts the two opposite	nonzero signs established above. Therefore $ Q_I^{[N]}$ is not injective. The diffeomorphism \eqref{eq:noninj-x-coordinates} transfers this failure of injectivity to $Q_I$ on $\mathcal C_N$.  
	%Finally, the componentwise fractional-linear correspondence of	Proposition~\ref{prop:mobius} shows that equality of the $N$	modal responses is equivalent to equality of the corresponding NtD  modal eigenvalues. Hence $\Lambda_I$ is also noninjective for the constructed geometry.
\end{proof}

\begin{rem}\label{rem:noninj-scope}
	The two four-layer conductivity profiles in the proof	of Lemma~\ref{lem:noninj-four-layer-x} are witnesses for a change	of Jacobian orientation, not an explicitly identified pair with	equal modal data. The existence of two distinct profiles with	identical measurements follows from the topological argument.
\end{rem}

\begin{rem}\label{rem:allN-scope}
Note that Theorem~\ref{thm:noninj-allN}  does not assert noninjectivity for every prescribed geometry, nor that a single pair of conductivities has identical responses at all Fourier orders. In the induction, the additional inner radii are chosen successively sufficiently small; all radii remain positive and strictly ordered.
\end{rem}

\section{Numerical experiments}\label{sec:numerical}

We present three sets of numerical experiments to illustrate the analytical results. First, we verify the correspondence between the exterior modal responses and the interior  NtD eigenvalues. Then we examine the nondegeneracy of the mixed polarization secant matrix in the three-layer case as the middle interface varies. Last, we investigate the Jacobian sign-change mechanism underlying the four-layer noninjectivity construction and its propagation to five layers.

\subsection{Modal consistency}

\begin{figure}[htb!]
	\centering
	\includegraphics[width=\linewidth]
	{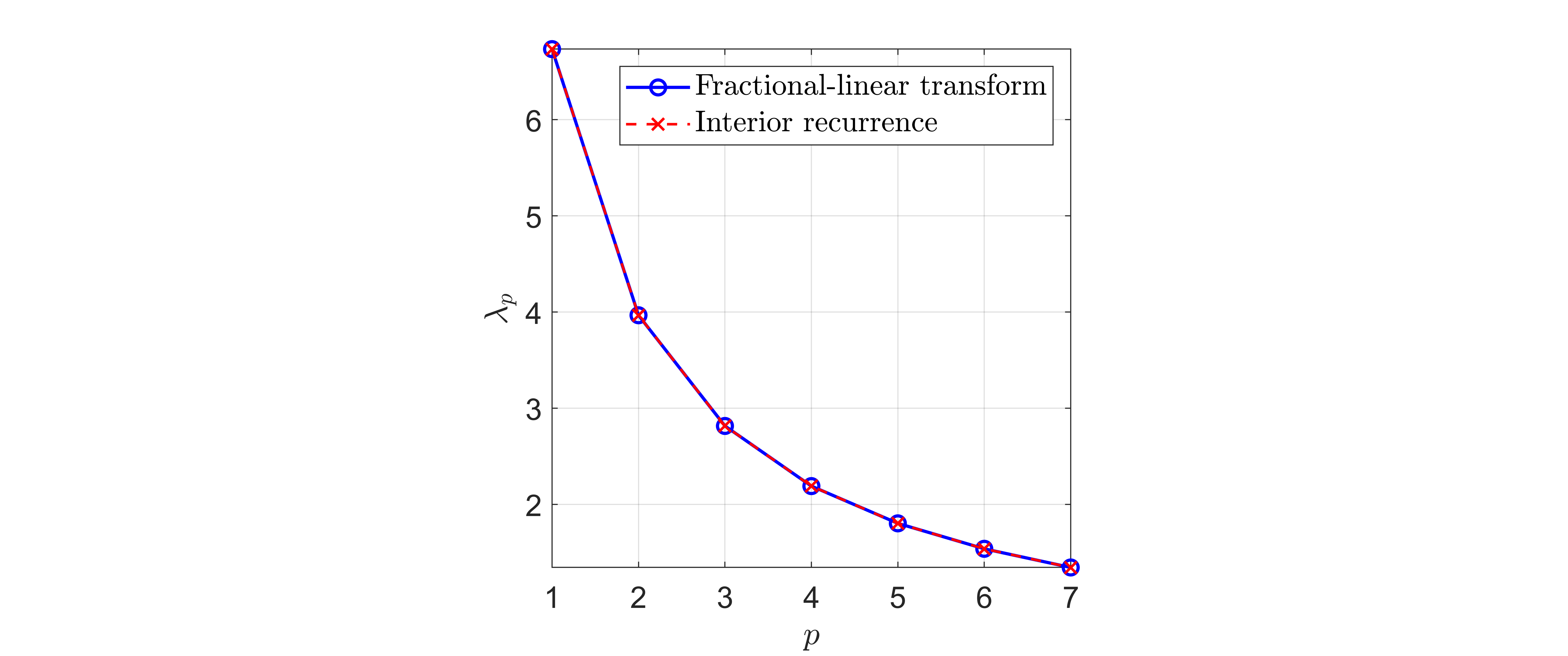}
	\caption{The comparison of the NtD eigenvalues $\lambda_p$ obtained from the fractional-linear transformation \eqref{eq:mobius} and the interior transfer recurrence \eqref{eq:transfer} for the seven-layer configuration.}
	\label{figseven}
\end{figure}

We first examine the correspondence in Proposition~\ref{prop:mobius} for a seven-layer configuration, with
$r_i = 7-i+1$, $i=1,\ldots,7$, $
\sg=(0.70,1.28,0.58,1.64,2.83,1.33,1.77)$ and $
I=(1,2,3,4,5,6,7)$.
For each $p\in I$, the exterior modal response $q_p$ is computed from the polarization-matrix representation \eqref{eq:qM}. The corresponding NtD eigenvalue $\lambda_p$ is then evaluated independently by two methods: the interior transfer recurrence \eqref{eq:transfer} and the fractional-linear transformation \eqref{eq:mobius}. The results are shown in Figure~\ref{figseven}. The two sets of eigenvalues are indistinguishable at the scale of the plot, with discrepancies attributable to floating-point rounding. This provides a numerical consistency check of the exact correspondence between the exterior modal responses and the NtD eigenvalues of the interior radial Calder\'on problem.

\subsection{Three-layer uniqueness: dependence on the middle radius}
We next investigate the nondegeneracy condition \eqref{eq:uniform-TN} in the three-layer setting. Fix $r_1=1$, $r_3=0.43$ and $I=(1,3,5)$,
and allow the middle radius $r_2$ to vary in $(r_3,r_1)$. For a prescribed pair of admissible conductivity vectors $(\sg,\widetilde\sg)$,we define
\[
D_{\sg,\widetilde\sg}(r_2)
:=
\det T_I\bigl(\sg,\widetilde\sg;1,r_2,0.43\bigr),
\]
where the dependence of the mixed polarization secant matrix $T_I$ on the interface radii is indicated explicitly. We consider the following five conductivity pairs:
\begin{equation}\label{eq:num-T-pairs}
\begin{aligned}
(\sg^{(1)},\widetilde\sg^{(1)})
&=((0.68,1.10,0.52),(0.55,1.41,0.78)),\\
(\sg^{(2)},\widetilde\sg^{(2)})
&=((0.68,1.11,0.46),(1.35,0.62,1.45)),\\
(\sg^{(3)},\widetilde\sg^{(3)})
&=((1.25,0.62,1.48),(1.25,0.62,1.48))\\
(\sg^{(4)},\widetilde\sg^{(4)})
&=\((0.82,1.45,0.68)\)	\((1.42,0.73,1.62)\)\\
(\sg^{(5)},\widetilde\sg^{(5)})
&=\((1.62,0.83,1.35)\)	\((0.48,1.22,0.65)\)
.
\end{aligned}
\end{equation}
The third pair, for which $\sg^{(3)}=\widetilde\sg^{(3)}$, is included to illustrate that the nondegeneracy condition also applies on the diagonal of the conductivity parameter space.

\begin{figure}[htbp]
	\centering
	\includegraphics[width=1\linewidth]
	{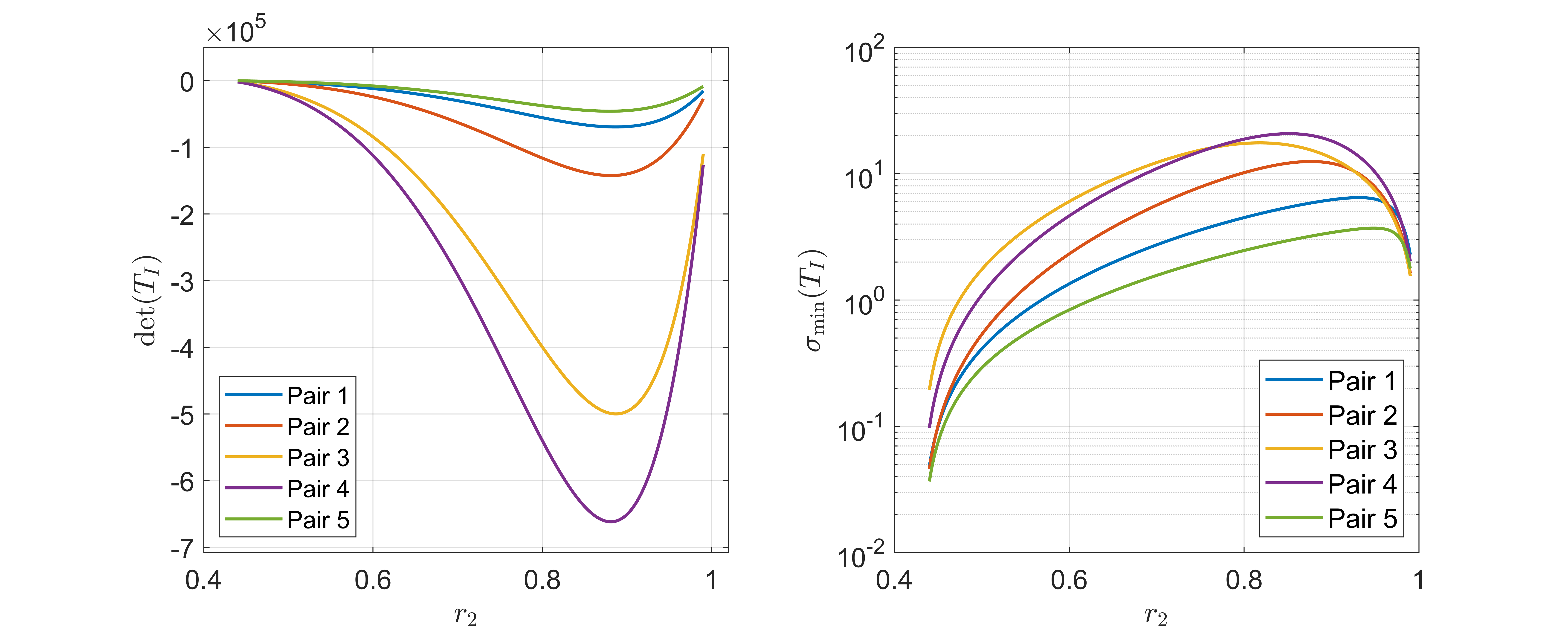}
	\caption{The dependence of the three-layer mixed polarization secant matrix $T_I$ on the middle interface radius $r_2$, with $r_1=1$, $r_3=0.43$, $I=(1,3,5)$, and the five conductivity pairs in \eqref{eq:num-T-pairs}. Left: the determinant $\det (T_I)$. Right: the smallest singular value $\sigma_{\min}(T_I)$. 
	}
	\label{fig:num-three-T}
\end{figure}

Figure~\ref{fig:num-three-T} shows the determinant $D_{\sg^{(j)},\widetilde\sg^{(j)}}(r_2)$ and the smallest singular value $\sigma_{\min}(T_I)$ of the corresponding matrix $T_I$ for the five conductivity pairs. Throughout the sampled interval $r_2\in[0.431,0.999]$, all computed determinants are negative, while the smallest singular values remain strictly positive. Thus, no singularity is detected for any of the tested configurations.
The smallest singular values $\sigma_{\min}(T_I)$ decrease as $r_2$ approaches either limiting interface radius. In the limits, two adjacent interfaces coalesce and the three-layer geometry degenerates into a two-layer configuration. We emphasize that condition \eqref{eq:uniform-TN} requires invertibility of $T_I$ for every admissible pair $(\sg,\widetilde\sg)$. The numerical results concern only five prescribed pairs and finitely many interface radii. They are therefore consistent with the global nondegeneracy result proved in Section~\ref{sec:conditional-intro}.

\subsection{Four- and five-layer Jacobian asymptotics}

We now turn to the Jacobian sign-change mechanism  in establishing noninjectivity for four or more layers. Consider the four-layer configuration in Lemma~\ref{lem:noninj-four-layer-x}:
\begin{equation}\label{eq:num-matlab-four}
(R_1,R_2,R_3,R_4)=(1,e^{-t},e^{-2t},e^{-4t}),
\quad
\bm\beta(a)=(-a^{-1},-a^{-1},a^{-1},a^{-1}),
\quad 0<a<1.
\end{equation}
For a fixed ordered set $I=(p_1,p_2,p_3,p_4)$, let
\[
V_I=\prod_{1\le i<j\le4}(p_j-p_i)>0,
\quad
\mathcal S_I(t,a)
=\frac{\det J_I^{[4]}(\bm\beta(a))}{V_It^6}.
\]
The asymptotic expansion \eqref{eq:noninj-four-asymptotic} yields for every fixed $a\in(0,1)$.
\begin{equation}\label{eq:num-matlab-limit}
\mathcal S_I(t,a)\longrightarrow
\mathcal S_0(a):=
\frac{4a^8(a^6-5a^4-a^2+1)}{(1-a^2)^8}\;
\mbox{ as }\; t\to0^+.
\end{equation}

Table~\ref{tab:num-matlab-four}(a) compares the normalized Jacobian determinants at $t=10^{-4}$ with their asymptotic limits for two choices of Fourier orders. In both cases, the computed determinants have opposite nonzero signs at $a=1/4$ and $a=3/4$, in agreement with the sign change predicted by \eqref{eq:num-matlab-limit}.

\begin{table}[htb!]
	\centering\small
\begin{threeparttable}
\caption{Normalized  Jacobian determinants for (a) four layers at $t=10^{-4}$, versus the asymptotic limit $\mathcal S_0(a)$ in \eqref{eq:num-matlab-limit}, and (b) five-layer, by the leading Schur-complement term in \eqref{eq:num-matlab-five-leading}, with $t=0.02$ and $I=(1,2,3,4,5)$.}
	\label{tab:num-matlab-four}
\begin{tabular}{cc} 
(a) four-layer & (b) five-layer\\
	\begin{tabular}{@{}cccc@{}}
		\toprule
		$I$ & $a$ & $\mathcal S_I(10^{-4},a)$ & $\mathcal S_0(a)$\\
		\midrule
		$(1,2,3,4)$ & $1/4$ & $\phantom{-}9.36374980\times10^{-5}$ & $\phantom{-}9.39189514\times10^{-5}$\\
		$(1,2,3,4)$ & $3/4$ & $-2.78463273\times10^{2}$ & $-2.88370741\times10^{2}$\\
		$(1,2,4,7)$ & $1/4$ & $\phantom{-}9.35252492\times10^{-5}$ & $\phantom{-}9.39189514\times10^{-5}$\\
		$(1,2,4,7)$ & $3/4$ & $-2.74618994\times10^{2}$ & $-2.88370741\times10^{2}$\\
		\bottomrule
	\end{tabular}
& {	\begin{tabular}{@{}ccc@{}}
		\toprule
		$\varepsilon$ & $\mathcal R(\varepsilon,1/4)$ & $\mathcal R(\varepsilon,3/4)$\\
		\midrule
		$0.03$  & $\phantom{-}1.092011$ & $-0.321369$\\
		$0.01$  & $\phantom{-}0.985607$ & $\phantom{-}0.800211$\\
		$0.003$ & $\phantom{-}0.990053$ & $\phantom{-}0.970367$\\
		$0.001$ & $\phantom{-}0.996118$ & $\phantom{-}0.993181$\\
		\bottomrule
	\end{tabular}}

\end{tabular}
\end{threeparttable}

\end{table}

\begin{figure}[htbp]
	\centering
	\includegraphics[width=0.75\linewidth]{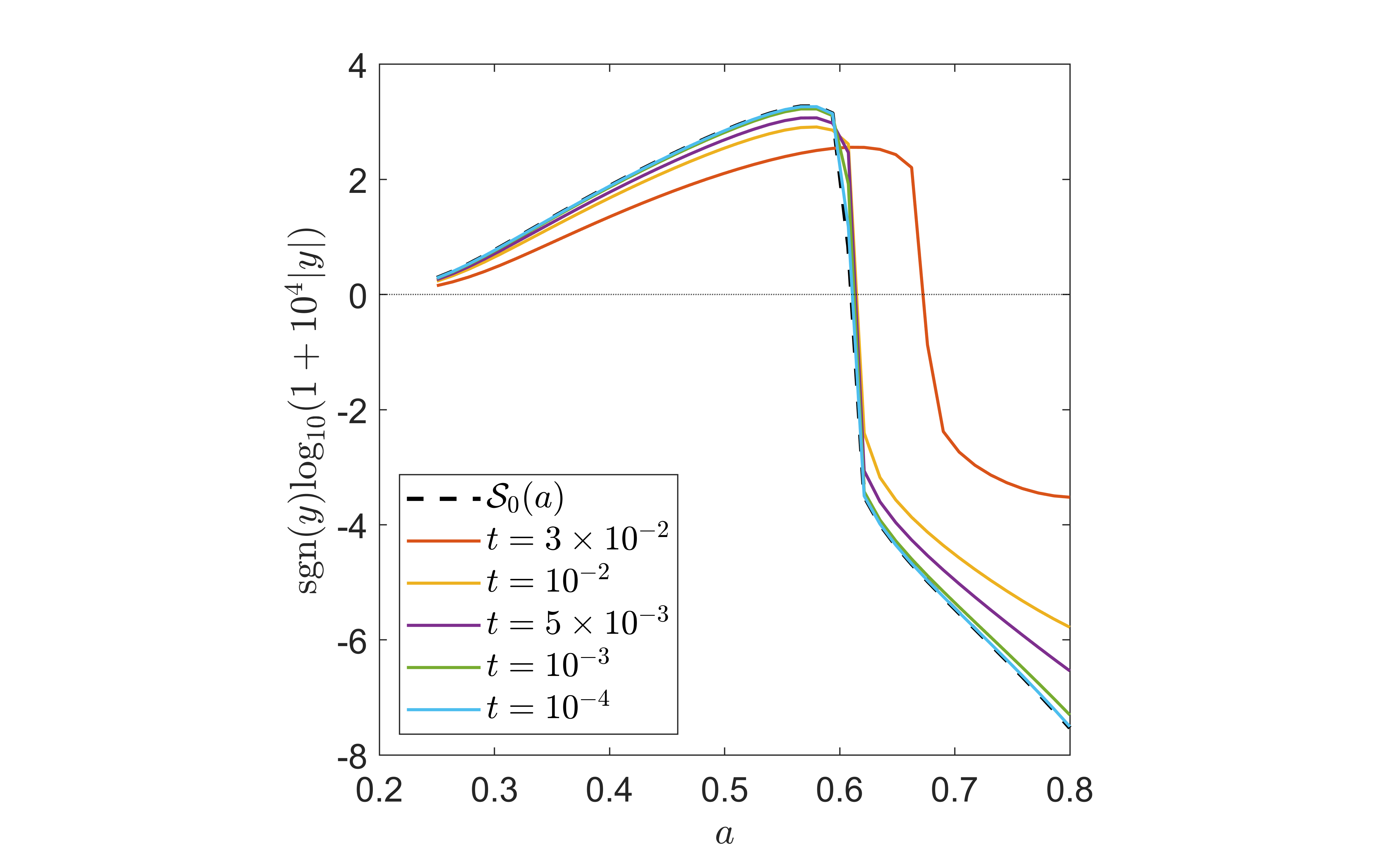}
	\caption{Four-layer Jacobian sign change for $I=(1,2,3,4)$. The solid curves represent the transformed normalized  values of $\mathcal S_I(t,a)$ for $t=3\times10^{-2},10^{-2},5\times10^{-3},10^{-3}$, and $10^{-4}$. The dashed curve represents the transformed asymptotic limit $\mathcal S_0(a)$.
	}
	\label{fig:num-matlab-four}
\end{figure}

Figure~\ref{fig:num-matlab-four} shows the scaled determinants and the limiting function in \eqref{eq:num-matlab-limit}. To make both positive and negative values visible over several orders of magnitude, the vertical coordinate is transformed by the strictly increasing, sign-preserving function $y:=\mathcal S_I(t,a)\mapsto\operatorname{sgn}(y)\log_{10}(1+10^4|y|)$. As $t$ decreases, the numerical curves approach the limiting profile and the location of the sign change converges to the  prediction by the asymptotic expansion. These computations  provide numerical evidence of opposite Jacobian orientations for the same four-layer geometry. 

Finally, we examine the small-inner-layer asymptotic formula used to extend the four-layer construction to higher dimensions.
Fix $t=0.02$ in \eqref{eq:num-matlab-four}, set $I=(1,2,3,4,5)$ and $I'=(2,3,4,5)$, and add the squared radius $R_5=\varepsilon<R_4$ with $\beta_5=2$. By the identity \eqref{eq:noninj-det-lift},
\begin{equation}\label{eq:num-matlab-five-leading}
\det J_I^{[5]}(\bm\beta(a),2)
=\varepsilon\,\frac{\mathcal K_1^{[4]}(\bm\beta(a))}{4}
\det J_{I'}^{[4]}(\bm\beta(a))+o(\varepsilon)
\;
\mbox{ as }\;\varepsilon\to0^+.
\end{equation}
For the two values $a=1/4$ and $a=3/4$, the four-layer determinants in the leading term are nonzero and have opposite signs. Thus we consider the ratio
\[
\mathcal R(\varepsilon,a):=
\frac{\det J_I^{[5]}(\bm\beta(a),2)}
{\varepsilon\,[\mathcal K_1^{[4]}(\bm\beta(a))/4]
	\det J_{I'}^{[4]}(\bm\beta(a))},
\]
to assess the accuracy of the asymptotic approximation. Equation~\eqref{eq:num-matlab-five-leading} predicts
$ \mathcal R(\varepsilon,a)\rightarrow1$ as $\varepsilon\to0^+$ 
for each of these two fixed contrast parameters.

The numerical results in Table~\ref{tab:num-matlab-four}(b) agree with this prediction. For $\varepsilon=0.01$, $0.003$, and $0.001$, the ratios are positive at both contrast values, so the signs of the corresponding five-layer determinants agree with those of the four-layer leading terms and are therefore opposite. In contrast, at $\varepsilon=0.03$, the ratio is negative for $a=3/4$, and the two selected five-layer determinants no longer have opposite signs. This illustrates the importance of choosing the newly introduced innermost radius sufficiently small in order for the leading Schur-complement term to control the sign. These witnesses are not, by themselves, distinct conductivity configurations producing identical modal data; the corresponding failure of global injectivity follows from the topological argument in Theorem~\ref{thm:noninj-allN}.

\section{Concluding remarks}\label{sec6}
We have investigated the square-modal radial Calder\'on problem for piecewise constant conductivities with prescribed concentric interfaces. The key tools in the analysis include the equivalence of the interior NtD eigenvalues to the whole-space polarization response and a two-point matrix criterion for global injectivity. We have proved that this criterion holds for two and three layers with arbitrary distinct Fourier orders, whereas for every $N\geq4$ and every prescribed $N$-tuple of such orders there exists a strictly nested geometry for which injectivity fails.

\section*{Conflict of interest statement}
On behalf of all authors, the corresponding author states that there is no conflict of interest.

\section*{Data availability statement}
This is a mathematical paper containing all the necessary theoretical proofs. There are no data to be reported concerning this work.

\end{document}